\pdfoutput=1
\documentclass[11pt,reqno]{amsart}
\usepackage[T1]{fontenc}
\usepackage{lmodern,amsmath,amssymb,amsthm,mathtools}
\usepackage[letterpaper,hmargin=1in,vmargin=0.96in]{geometry}
\usepackage{microtype,xcolor,tikz}
\definecolor{ink}{HTML}{10505B}
\ifdefined\XeTeXversion\PassOptionsToPackage{xetex}{hyperref}\fi
\usepackage[colorlinks=true,linkcolor=ink,citecolor=ink,urlcolor=ink]{hyperref}
\hypersetup{pdftitle={First absolute moments of partial sums do not characterize the Gaussian law},
 pdfauthor={Jose Antonio Lara Benitez},
 pdfsubject={Characterization of probability laws by absolute moments of sums}}
\allowdisplaybreaks[2]
\numberwithin{equation}{section}
\newtheorem{theorem}{Theorem}
\newtheorem{lemma}{Lemma}[section]
\newtheorem{corollary}{Corollary}
\newcommand{\cond}{\mathfrak f}
\newcommand{\ii}{\mathrm i}
\newcommand{\Z}{\mathbb Z}
\newcommand{\R}{\mathbb R}

\newcommand{\C}{\mathbb C}
\newcommand{\E}{\mathbb E}
\newcommand{\one}{\mathbf 1}
\newcommand{\abs}[1]{\left|#1\right|}
\newcommand{\av}[1]{\langle #1\rangle}
\renewcommand{\Re}[1]{\operatorname{Re}\!\left(#1\right)}
\renewcommand{\Im}[1]{\operatorname{Im}\!\left(#1\right)}
\title[First absolute moments of partial sums]{First absolute moments of partial sums\\do not characterize the Gaussian law}
\author{Jose Antonio Lara Benitez}
\thanks{Lawrence Berkeley National Laboratory (LBL), Department of Statistics at the
University of California, Berkeley, and International Computer Science Institute (ICSI).
\href{mailto:jlarabenitez@lbl.gov}{\texttt{jlarabenitez@lbl.gov}}.}
\makeatletter
\renewcommand{\@settitle}{%
  \begingroup\centering\normalfont\fontsize{19}{22}\selectfont
  \bfseries\@title\par\endgroup}
\renewcommand{\@setauthors}{%
  \begingroup\centering\normalfont
  \vspace{12pt}{\large\authors\par}
  \vspace{3pt}{\small\itshape LBL \enspace\(\cdot\)\enspace
     UC Berkeley \enspace\(\cdot\)\enspace ICSI\par}
  \endgroup}
\makeatother
\date{}
\begin{document}

\begin{abstract}
In 1995 Braverman, Mallows and Shepp asked whether the first
absolute moments of all partial sums characterize the Gaussian law
once symmetry is dropped. They do not. We construct an asymmetric,
purely atomic law of mean zero and variance one whose independent
copies satisfy \(\E|X_1+\cdots+X_n|=\sqrt{2n/\pi}\) for every
\(n\ge1\), even though the law of each sum is mutually singular
with \(N(0,n)\). We can also choose the law to match the ordinary
Gaussian moments through any prescribed finite order. We use
\(5\)-adic residues to make the characteristic function return
arbitrarily close to one at high frequencies. Conjugate phases
cancel the oscillations caused by the geometric spacing of
these returns.
\end{abstract}

\maketitle

\section{Introduction}\label{sec:intro}

Suppose we add \(n\) independent observations drawn either from
the standard Gaussian law or from a fixed law concentrated on a
countable subgroup of \(\R\). A single sum distinguishes
the two laws almost surely, since it belongs to the subgroup with
probability zero in the Gaussian case and probability one in the
other. Yet we can choose the second law so that the expected
distance of the sum from zero is the same in both cases for
every \(n\).

Let \(S_n=X_1+\cdots+X_n\), where the \(X_i\) are independent
with a common law. Klebanov asked how much of this law one can
recover from \((\E|S_n|)_{n\ge1}\) \cite[p.~238]{BMS}.
For any law of mean zero and variance one, the central limit
theorem and the uniform \(L^2\) bound on \(S_n/\sqrt n\) imply
\(\E|S_n|/\sqrt n\to\sqrt{2/\pi}\). For standard Gaussian observations
the ratio equals its limit at every sample size, so
\begin{equation}\label{eq:question}
        \E|S_n|=\sqrt{2n/\pi}\qquad(n=1,2,\ldots).
\end{equation}
In 1995 Braverman, Mallows and Shepp proved that these identities
characterize the standard Gaussian among symmetric laws
\cite[Theorem~2.1 and its application, pp.~241--243]{BMS}.
They described recovery as a ``delicate nonlinear inverse problem''
and wrote that ``\emph{the general case remains (stubbornly) open}''
\cite[p.~238]{BMS}. For the Gaussian sequence they asked,
``what if symmetry is dropped?'' \cite[p.~245]{BMS}.
In the English edition, one of the authors suggested that an
asymmetric example might exist.

Thirty-one years later, we construct such a law. Its atoms are
the points of \(\sigma^{-1}\Lambda\) for some \(\sigma>1\), where,
following Enstad, Jakobsen and Luef \cite[p.~189]{EJL}, we write
\[
 \Lambda=\Z[1/5]=\left\{\frac{m}{5^r}:m\in\Z,\ r=0,1,2,\ldots\right\}.
\]
Each point has positive mass, so
\(\Pr\{S_n=0\}\ge\Pr\{X_1=0\}^n>0\) for every \(n\).
The proof of positivity uses the fact that every residue
modulo five is a sum of two nonzero residues. Modulo two,
the only such sum is zero. Two Fourier bounds single out
five among the odd primes (Appendix~\ref{sec:adic}).

Theorem~\ref{thm:law} also lets us match the ordinary Gaussian
moments through any prescribed finite order. The law may depend
on that order, but one law works for every \(n\).
Despite its asymmetry, the law has a characteristic function
that is real near zero.

\subsection*{The idea of the proof}
Let \(\varphi(t)=\E e^{\ii tX_1}\) be the characteristic function
of \(X_1\). We write \(\Re{z}=x\) and \(\Im{z}=y\) for
\(z=x+\ii y\) with \(x,y\in\R\). Independence gives
\(\E e^{\ii t S_n}=\varphi(t)^n\), so
\(\E\cos(t S_n)=\Re{\varphi(t)^n}\). Applying
\(\pi|x|=\int_\R(1-\cos(tx))\,dt/t^2\) to \(S_n\) and taking
expectations yields \cite[Eq.~(2.3), p.~240]{BMS}
\begin{equation}\label{eq:absolute}
 \E|S_n|=\frac1\pi\int_\R
        \frac{1-\Re{\varphi(t)^n}}{t^2}\,dt .
\end{equation}
For Gaussian observations the real part in \eqref{eq:absolute}
is \(e^{-nt^2/2}\). We lower this curve slightly near zero and
restore the lost area at distant frequencies. The challenge is
to find one characteristic function whose powers balance the two
areas, with weight \(t^{-2}\), for every \(n\).

The size of the loss near zero tells us how much the distant
frequencies must contribute. Suppose
\(\varphi(t)-e^{-t^2/2}\sim-c|t|^{2J+4}\) as \(t\to0\), with
\(c>0\) and \(J=2j+1/2\) for a large integer \(j\).
At \(t=u/\sqrt n\) for fixed \(u\ne0\), the difference has order
\(n^{-J-2}\). Passing to the difference of the \(n\)-th powers
and weighting by \(t^{-2}\) each supply a factor of \(n\).
The width \(n^{-1/2}\) then brings the loss to order
\(n^{-J-1/2}\). If the distant peaks have this same width after
taking powers, their weights and phases must together supply
the remaining factor \(n^{-J}\).

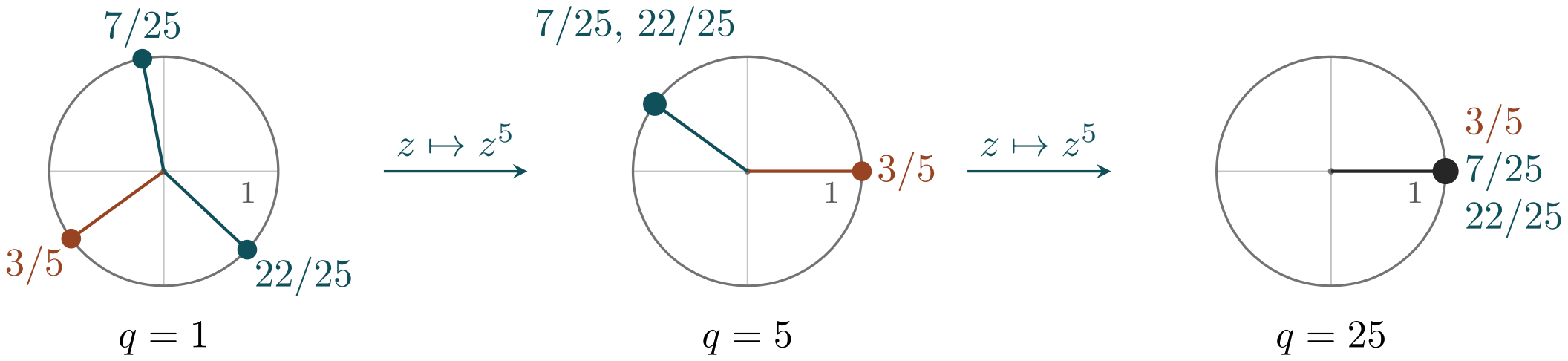
\begin{figure}[!ht]
\centering
\begin{tikzpicture}[x=1cm,y=1cm,>=stealth,
                    every node/.style={font=\small,inner sep=1.6pt}]
  \definecolor{clay}{HTML}{984321}
  \foreach \c/\q in {0/1,5.2/5,10.4/25}{
    \begin{scope}[xshift=\c cm]
      \draw[black!23,line width=.38pt] (-1.02,0)--(1.02,0)
                         (0,-1.02)--(0,1.02);
      \draw[black!55,line width=.62pt] (0,0) circle (1.02);
      \fill[black!55] (0,0) circle (.8pt);
      \node[below,black!65,font=\scriptsize] at (.75,-.035) {\(1\)};
      \node at (0,-1.49) {\(q=\q\)};
    \end{scope}
  }
  \foreach \c in {2.6,7.8}{
    \draw[->,line width=.62pt,ink] (\c-.64,0)--(\c+.64,0)
        node[midway,above=2pt] {\(z\mapsto z^5\)};
  }
  \draw[ink,thick] (100.8:1.02)--(0,0)--(316.8:1.02);
  \draw[clay,thick] (0,0)--(216:1.02);
  \fill[ink] (100.8:1.02) circle (2.5pt)
          node[above=1pt] {\(7/25\)};
  \fill[ink] (316.8:1.02) circle (2.5pt)
          node[below right] {\(22/25\)};
  \fill[clay] (216:1.02) circle (2.5pt)
          node[below left] {\(3/5\)};
  \begin{scope}[xshift=5.2cm]
    \draw[clay,thick] (0,0)--(0:1.02);
    \draw[ink,thick] (0,0)--(144:1.02);
    \fill[clay] (0:1.02) circle (2.5pt)
          node[right=2pt] {\(3/5\)};
    \fill[ink] (144:1.02) circle (3pt)
          node[above=13pt,xshift=-5pt] {\(7/25,\,22/25\)};
  \end{scope}
  \begin{scope}[xshift=10.4cm]
    \draw[black!85,thick] (0,0)--(0:1.02);
    \fill[black!85] (0:1.02) circle (3.3pt)
          node[right=3pt,align=left] {\textcolor{clay}{\(3/5\)}\\
                 \textcolor{ink}{\(7/25\)}\\\textcolor{ink}{\(22/25\)}};
  \end{scope}
\end{tikzpicture}
\caption{Three atoms at three frequencies. Each fraction \(x\)
labels the phase \(e^{2\pi\ii qx}\) of the atom \(x/\sigma\). At \(q=5\), the points for \(7/25\)
and \(22/25\) coincide. At \(q=25\), all three coincide at \(1\).}\label{fig:returns}
\end{figure}

Wherever \(|\varphi|\le r<1\), powers decay exponentially.
To obtain a polynomial contribution away from zero, we need
\(|\varphi|\) to return arbitrarily close to one. The denominators
in \(\Lambda\) make this possible. At frequency \(2\pi\sigma q\)
the atom \(x/\sigma\) contributes the phase \(e^{2\pi\ii qx}\),
so multiplying \(q\) by five raises every phase to its fifth
power (Figure~\ref{fig:returns}).

Because \(7\) and \(22\) both reduce to \(2\) modulo five,
moving mass between the atoms indexed by \(7/25\) and \(22/25\)
changes the average at \(q=1\) and preserves it at every multiple
of five. At \(q=5^g\), \(g=0,1,\ldots\), the atom \(x/\sigma\)
with \(x=m/5^r\) has phase one whenever \(r\le g\). The combined
mass of these atoms tends to one as \(g\) increases. Since the
atoms are dense, their phases cannot all coincide at any fixed
nonzero frequency. Thus
\[
 \varphi(2\pi\sigma5^g)\longrightarrow1,\qquad
 |\varphi(t)|<1\quad(t\ne0).
\]

These \emph{returns} violate Cram\'er's condition
\(\limsup_{|t|\to\infty}|\varphi(t)|<1\). Extending Braverman
\cite{Br}, Il'inskii and Chistyakov \cite[Theorem~3]{IC} proved
Gaussian uniqueness under this condition when \(\varphi\) is
real near zero. Corollary~\ref{cor:sharp} shows that the
pointwise bound above cannot replace it.

The phases that have yet to reach one let us adjust each peak.
At \(q=5^g\), the phase of \(x=m/5^r\) with \(r>g\) depends only
on \(m\) modulo \(5^{r-g}\). To keep the choices consistent
across scales we use \(5\)-adic integers, which record compatible
residues modulo \(5,25,125,\ldots\) \cite{Gou,Bril}.
We build the fractional part of \(\sigma X_1\) from independent
jumps modulo one (Section~\ref{sec:residue}). Each jump of
denominator \(5^r\) takes its numerator from the first \(r\)
digits of a draw from a common law on the \(5\)-adic units,
the elements with nonzero first digit.

To average these phases, we view them as additive characters
on \(\Z_5\). For instance, \(7/25\) gives
\(q\mapsto e^{2\pi\ii\,7[q]_{25}/25}\), where \([q]_{25}\) is
the residue modulo \(25\). Every continuous character arises
from a unique element of \(\Lambda\) modulo one
\cite[p.~190]{EJL}. The uniform average over the units is a
normalized Ramanujan sum \cite[Eqs.~(2.5) and~(2.7)]{Ram}.
Appendix~\ref{sec:adic} uses it to explain the choice of five.

\subsection*{From geometric scales to a power law}
A peak of modulus \(e^{-\lambda}\) decays to \(e^{-n\lambda}\)
at time \(n\). A continuum of rates produces a power law.
In Euler's gamma integral
\(\Gamma(z)=\int_0^\infty e^{-u}u^{z-1}\,du\), \(\Re{z}>0\),
substitute \(u=s\lambda\) for a rescaled sample size \(s>0\).
Then
\begin{equation}\label{eq:gamma}
 \frac1{\Gamma(J)}\int_0^\infty e^{-s\lambda}\lambda^{J-1}\,d\lambda
    =s^{-J}\qquad(J>0).
\end{equation}
We have only countably many peaks. Along \(q=5^gm\) with \(m\)
fixed and prime to five, increasing \(g\) by one divides the weight
\(t^{-2}\) by \(25\). We multiply the rate by \(0<\rho<1\),
where \(\rho^J=1/25\). Consider the model sum
\[
 D_{\rm geom}(s)=\sum_{g\in\Z}5^{-2g}e^{-s\rho^g}.
\]
The integer frequencies \(q=5^gm\) correspond to \(g\ge0\).
The terms with \(g<0\) are exponentially small for large \(s\)
and give exact scaling, \(D_{\rm geom}(s/\rho)=5^{-2}D_{\rm geom}(s)\).
Thus \(s^JD_{\rm geom}(s)\) is periodic in \(\log s\) with period
\(\log(1/\rho)\) \cite{FGD}. To recover \eqref{eq:gamma} up to a
constant we must cancel its nonconstant Fourier modes.

Summing over all \(m\) prime to five superposes copies of this
profile. A positive real rate \(\lambda_m\) shifts it by
\(\log\lambda_m\) and scales its weight by \(\lambda_m^{-J}\).
A constant sum would require the weighted shifts to be uniform
on the circle, impossible for a countable set
(Section~\ref{sec:harmonics}).

Braverman, Mallows and Shepp identified complex characteristic
functions as the obstacle to their argument \cite[p.~245]{BMS}.
We exploit this freedom by pairing conjugate rates at opposite
frequencies. Their exponentials have average
\[
 \tfrac12\big(e^{-s(\lambda+\ii\theta)}+e^{-s(\lambda-\ii\theta)}\big)
           =e^{-s\lambda}\cos(s\theta)
 \qquad(\lambda>0,\ \theta\in\R).
\]
This quantity can have either sign even though every atom has
positive mass.

An equally weighted grid of \(M\) shifts multiplies the
\(k\)-th Fourier coefficient by
\[
 \frac1M\sum_{r=0}^{M-1}e^{2\pi\ii kr/M}=\one_{\{M\mid k\}} .
\]
It cancels the first \(M-1\) harmonics but leaves the \(M\)-th
unchanged. We choose the complex rates so that a finer grid
dominates before this first surviving harmonic. Small changes
of the shifts then cancel the remaining errors.

The peak centers have measure zero in \eqref{eq:absolute}.
To control the integral we give each peak a common local factor
\(F\) and adjust the rates across the interval as \(t^{-2}\)
varies. The returns then contribute a constant times
\(n^{-J}\int F^n\) up to an exponentially small error.
Near zero, integrating over the levels of \(F\) turns multiplication
by \(n^{-J}\) into convolution via \eqref{eq:gamma} and produces
the opposite term.

On two side intervals we vary the phase with a sine series.
For constant weights the change in the \(n\)-th integral
selects the \(n\)-th coefficient. Building on Il'inskii and Chistyakov
\cite[Example~1 and Lemma~2]{IC}, we control the varying weights
and solve for all coefficients at once.

To prove positivity after Fourier inversion, we group the atoms
\(x/\sigma\) by the fractional part of \(x\). A class can have
arbitrarily small mass, so we bound each correction relative to
the mass of its own class.

\subsection*{Structure of the proof}
Section~\ref{sec:steps} states Theorem~\ref{thm:law} and its corollaries.
Sections~\ref{sec:bounds}--\ref{sec:proof} prove it from three lemmas
and give the masses in \eqref{eq:mass}.
Section~\ref{sec:local} proves Lemmas~\ref{lem:central} and~\ref{lem:side}.
Section~\ref{sec:residue} reduces Lemma~\ref{lem:returns} to the power
law in Lemma~\ref{lem:power}. Sections~\ref{sec:harmonics}--\ref{sec:discrete}
prove this law at the peak centers, Section~\ref{sec:continuous}
extends it to nearby frequencies, and Section~\ref{sec:coeff}
constructs the corresponding masses \(\beta_z\).
Appendix~\ref{sec:adic} gives the \(5\)-adic calculations.

\section{The counterexample and its proof}\label{sec:law}

\subsection{The step law}\label{sec:steps}
Let \(X_1,X_2,\ldots\) be independent copies of \(X\), and write
\(S_n=X_1+\cdots+X_n\). The identities \eqref{eq:question} already
force mean zero and variance one \cite[p.~245]{BMS}.
The mean vanishes because \(n|\E X|\le\E|S_n|=O(\sqrt n)\).
The same bound on \(\E|S_n|\) implies finite variance by
Esseen and Janson \cite{EJ}. The central limit argument in the
introduction now gives
\(\E|S_n|/\sqrt n\to\sqrt{2\operatorname{Var}(X)/\pi}\),
which fixes the variance at one.

\begin{theorem}\label{thm:law}
For every sufficiently large integer \(j\) there are \(\sigma>1\)
and strictly positive masses \((p_x)_{x\in\Lambda}\) summing to one
such that the law
\[
             \Pr\{X=x/\sigma\}=p_x \qquad(x\in\Lambda)
\]
has the following properties.
\begin{enumerate}
\item[\textup{(i)}] It has no center of symmetry. Its characteristic
function \(\varphi\) is real in a neighborhood of zero.
\item[\textup{(ii)}] For every integer \(n\ge1\),
\(\displaystyle \E|S_n|=\sqrt{2n/\pi}\).
\item[\textup{(iii)}] Its moments through order \(4j+4\) are Gaussian.
For \(0\le k\le4j+4\),
\[
 \E X^k=\begin{cases}
  0 &\text{if \(k\) is odd},\\
  (k-1)!! &\text{if \(k\) is even},
 \end{cases}
 \qquad\text{and}\qquad \E|X|^{4j+5}=\infty .
\]
Here \((-1)!!=1\).
\end{enumerate}
\end{theorem}

Since \(\Lambda\) is closed under addition, \(S_n\) belongs to
\(\sigma^{-1}\Lambda\) with probability one. The Gaussian \(N(0,n)\)
gives that countable set probability zero. Thus the two
sums have mutually singular laws for every \(n\ge1\), even though
their first absolute moments agree.

\begin{corollary}\label{cor:sqrt}
There is a real random variable \(\widetilde X\) with an atom
at zero whose law differs from every Gaussian law, including
point masses, and whose independent copies \(\widetilde X_i\) satisfy
\[
 \E|\widetilde X_1+\cdots+\widetilde X_n|=\sqrt n\qquad(n\ge1).
\]
\end{corollary}
\begin{proof}
Set \(\widetilde X=\sqrt{\pi/2}\,X\) in Theorem~\ref{thm:law}.
The identity follows from \(\sqrt{\pi/2}\,\sqrt{2n/\pi}=\sqrt n\).
The atom at zero rules out a Gaussian of positive variance, while
\(\operatorname{Var}(\widetilde X)=\pi/2\) rules out a point mass.
A center of symmetry for \(\widetilde X\) would rescale to one
for \(X\), so the example is asymmetric in these units as well.
\end{proof}

\begin{corollary}\label{cor:sharp}
There is an asymmetric, non-Gaussian law with an atom at zero
satisfying \eqref{eq:question} whose characteristic function
\(\varphi\) is real near zero and satisfies
\[
                  |\varphi(t)|<1\qquad(t\ne0).
\]
For some \(\sigma>1\) we have \(\varphi(2\pi\sigma5^g)\to1\)
as \(g\to\infty\) through integers, so \(\limsup_{|t|\to\infty}|\varphi(t)|=1\).
\end{corollary}
\begin{proof}
Take the law in Theorem~\ref{thm:law}. If \(|\varphi(t)|=1\),
the phases \(e^{\ii tx/\sigma}\) must all agree, and the atom at
zero fixes their common value at one. Taking \(x=5^{-r}\) yields
\(t/(2\pi\sigma5^r)\in\Z\) for every \(r\), forcing \(t=0\).
For each \(x\in\Lambda\) the phase \(e^{2\pi\ii5^gx}\) equals one
for all sufficiently large \(g\), so dominated convergence proves
the asserted limit.
\end{proof}

Corollary~\ref{cor:sharp} separates two high-frequency conditions.
Even when \(\varphi\) is real near zero, pointwise strict inequality
cannot replace Cram\'er's condition in \cite[Theorem~3]{IC}.
The returns themselves occur for every purely atomic law.
Indeed, compactness of the unit circle and a diagonal argument
give integers \(k_j\) with \(k_{j+1}-k_j\to\infty\) such that
\(e^{\ii k_jx}\) converges at every atom \(x\). At the differences
\(k_{j+1}-k_j\) the phases tend to one, so dominated convergence
gives \(\varphi(k_{j+1}-k_j)\to1\).

An absolutely continuous component of mass \(a>0\) changes this
conclusion. Its contribution vanishes at infinity by the
Riemann--Lebesgue lemma, leaving
\(\limsup_{|t|\to\infty}|\varphi(t)|\le1-a\).
By \cite[Theorem~3]{IC}, a counterexample with such a component
would need nonreal values of \(\varphi\) arbitrarily close to
zero. Whether an absolutely continuous counterexample exists
remains open.

A second question concerns the moments of \(X\). Our construction
leaves open whether a counterexample can have all moments finite.
Although Theorem~\ref{thm:law} allows any prescribed finite order
of agreement, matching the Gaussian moments at every order would
force Gaussianity. Monotone convergence in the series for \(\cosh(tX)\)
would then give \(\E\cosh(tX)=e^{t^2/2}\). Since
\(e^{|tX|}\le2\cosh(tX)\), we could take expectations term by
term in the exponential series to obtain \(\varphi(t)=e^{-t^2/2}\).

\smallskip
\noindent\emph{Related characterization results.}
Neupokoeva \cite{Neu} proved uniqueness among symmetric laws
whose characteristic functions decrease on \((0,\infty)\)
\cite[p.~238]{BMS}. For target sequences other than the Gaussian
one, Il'inskii and Chistyakov \cite[Example~2]{IC} found distinct
symmetric laws satisfying Cram\'er's condition with identical
first absolute moments at every time.
Urbanik \cite{Urb} studied the corresponding problem on
\([0,\infty)\) with \(\E f(S_n)\) in place of \(\E|S_n|\).
The set of observation times also matters. Peligrad and Utev
\cite[Corollary~2]{PU} proved that a process starting at zero with
independent increments has Brownian finite-dimensional distributions
if its mean absolute increments agree with those of Brownian
motion on every subinterval of \([0,1]\).

\subsection{Three estimates for the construction}\label{sec:bounds}
We build the law of \(Y=\sigma X\) on \(\Lambda\), with
characteristic function \(\Psi(t)=\varphi(\sigma t)\).
Each possible value \(x\) has a unique representation \(x=u+k\)
with \(k\in\Z\) and fractional part \(u\in H=\Lambda/\Z\)
represented in \([0,1)\). We first choose the total mass
\(\nu(u)\) of each class \(u+\Z\), then divide it among the
points of that class.

\smallskip
\noindent\emph{Fourier conventions.}
We use \(e^{\ii tx}\) for characteristic functions and
\(\widehat\nu(q)=\sum_{u\in H}e^{2\pi\ii qu}\nu(u)\) for the
corresponding transform on \(H\). We use angular frequency
\(w\) for characteristic functions and frequency \(\xi\) in
cycles for the band estimates in Section~\ref{sec:bands}.
The corresponding inverse transforms are
\[
 \check f(y)=\mathcal F^{-1}f(y)
    =\frac1{2\pi}\int_\R f(w)e^{-\ii wy}\,dw,\qquad
 f^\vee(y)=\int_\R f(\xi)e^{2\pi\ii y\xi}\,d\xi .
\]
For a sequence, \(f^\vee\) uses the corresponding sum.
To recover a coefficient on \(\Z_5\) we integrate against the
conjugate character (Appendix~\ref{sec:adic}). Write
\(\av y=1+|y|\).

\smallskip
\noindent\emph{The equation to solve.}
Increasing the frequency by \(2\pi q\), \(q\in\Z\), multiplies
the phase of every point of \(u+\Z\) by \(e^{2\pi\ii qu}\).
If \(f_u\) is the contribution of this class to \(\Psi\) on
\([-\pi,\pi]\), then
\[
 \Psi(2\pi q+v)=\sum_{u\in H}e^{2\pi\ii qu} f_u(v),
 \qquad
 p_{u+k}=\frac1{2\pi}\int_{-\pi}^{\pi} f_u(v)e^{-\ii(u+k)v}\,dv .
\]
We prescribe the \(f_u\) on \([-\pi,\pi]\) and prove that all
these coefficients are positive. By \eqref{eq:absolute}, the required equations are
\begin{equation}\label{eq:In}
 I_n(\Psi):=\int_\R
   \frac{\Re{\Psi(t)^n}-e^{-n\sigma^2t^2/2}}{t^2}\,dt=0
       \qquad(n\ge1).
\end{equation}

\smallskip
\noindent\emph{Scales.}
The sample size \(n\) ranges over all positive integers.
We choose the initial grid size \(N\) once for the whole sequence.
Take \(N\) to be a sufficiently large power of two and choose
\(j\) with \(J=2j+\tfrac12\ge N^{200}\). Put
\[
 \alpha=2J+4=4j+5,\qquad L=2+J/2,\qquad
 B=10j+16>\alpha+3+2(L+J).
\]
This choice of \(J\) makes \(\alpha\equiv1\pmod4\).
The sign of the inverse Fourier transform of the cusp then gives
a positive tail, as shown in Section~\ref{sec:local}.
The grids in Lemma~\ref{lem:power} depend on \(N,J\). The side
frequency in Section~\ref{sec:local} depends on \(B\). We fix
these choices before taking \(\sigma\) large. The three lemmas hold for all sufficiently
large \(\sigma\) and all integers \(n\ge1\). The constants may
depend on \(N,J\) and the choices above, but are uniform in
\(\sigma,n\), the residue and the spatial variable on the stated ranges.

\begin{center}
\small
\renewcommand{\arraystretch}{1.22}
\begin{tabular}{@{}ll@{}}
\hline
Parameter & Role in the estimates\\
\hline
\(A=1000\log\sigma\) & The discarded returns cost \(e^{-An/8}=\sigma^{-125n}\).\\
\(T_\sigma=64\log\sigma\) & Cutting off the central profile costs \(e^{-0.45nT_\sigma}\le\sigma^{-25n}\).\\
\(W=2\sqrt{T_\sigma}\), \(d=W/\sigma\) & The profile has \(|w|\le W\) in \(w=\sigma v\), hence \(|v|\le d<\pi/4\).\\
\(\epsilon=\sigma^{-4}\) & The side correction has size \(\epsilon\), with \(\epsilon^{-n}\sigma^{-9n}=\sigma^{-5n}\).\\
\hline
\end{tabular}
\end{center}

\noindent\emph{The central interval and its translates.}
Let \(\nu_v=\nu_{-v}\) be probability laws on \(H\) for \(|v|\le d\)
with continuous masses, and write
\[
 \nu=\nu_0,\qquad z_q(v)=\widehat{\nu_v}(q).
\]
For a continuous real even \(F\) supported on \([-d,d]\), set
\(f_u^0(v)=F(v)\nu_v(u)\) there and zero elsewhere.
For \(q\in\Z\) and \(-\pi\le v<\pi\) define
\[
 \Psi_0(2\pi q+v)=\sum_{u\in H}e^{2\pi\ii qu}f_u^0(v)
   =\begin{cases} F(v)z_q(v),&|v|\le d,\\ 0,&|v|>d.\end{cases}
\]
Suppose \(|F|\le1\) and \(F(v)=e^{-\sigma^2v^2/2}+O_\sigma(|v|^\alpha)\)
near zero. Since \(z_0(v)=1\), subtracting \(F(t)^n\) from
\(\Psi_0(t)^n\) leaves only the intervals centered at \(2\pi q\)
with \(q\ne0\). We pair \(F(t)^n\) with the Gaussian on the whole
line and put \(t=2\pi q+v\) on each remaining interval. Thus
\begin{equation}\label{eq:split}
\begin{aligned}
 I_n(\Psi_0)
 &=\int_\R\frac{F(v)^n-e^{-n\sigma^2v^2/2}}{v^2}\,dv
     +\int_{-d}^{d} F(v)^n R_n(v)\,dv,\\
 R_n(v)&=\sum_{q\ne0}\frac{\Re{z_q(v)^n}}{(2\pi q+v)^2}.
\end{aligned}
\end{equation}
The first integrand is \(O_{\sigma,n}(|v|^{\alpha-2})\) at zero.
The sum converges absolutely by comparison with \(\sum_{q\ne0}q^{-2}\).
Our first lemma makes \(R_n(v)\) nearly constant in \(v\). It
also controls the change in each mass relative to \(\nu(u)\).

\begin{lemma}[Returns]\label{lem:returns}
For some \(c_D>0\) independent of \(\sigma\), one can choose
the laws \(\nu_v\) above with
strictly positive masses and with \(z_q(0)\) nonreal for some \(q\).
With \(z=v/(2\pi)\) and \(|v|\le d\),
\begin{equation}\label{eq:returns}
 \sum_{q\in\Z\setminus\{0\}} \frac{z_q(v)^n}{2}
 \big[(q+z)^{-2}+(q-z)^{-2}\big]
       =c_D(An)^{-J}+O(e^{-An/8}).
\end{equation}
For \(|w|\le W\),
\begin{equation}\label{eq:ratio}
 \nu_{w/\sigma}(u)/\nu(u)
       =1+\sigma^{-2}A^L w^2 M_u(w),
\end{equation}
where each \(M_u\) is real and even, and
\(\|M_u\|_{C^B([-W,W])}\le C_M\) for a constant \(C_M>0\)
independent of \(u\) and \(\sigma\).
\end{lemma}

Since \(z_{-q}(v)=\overline{z_q(v)}\), the left side of
\eqref{eq:returns} equals \(4\pi^2 R_n(v)\). Define
\[
 D_\sigma=\frac{c_D}{4\pi^2 A^J},\qquad
 \kappa=\frac{D_\sigma}{\sigma^2}.
\]
The contribution to cancel is \(D_\sigma n^{-J}\int_\R F^n\).
The next lemma gives the central profile in coordinates \(w=\sigma v\).

\begin{lemma}[Central interval]\label{lem:central}
There is a continuous even \(\Phi\colon\R\to[-1,1]\) supported on
\([-W,W]\), with \(\Phi(0)=1\) and
\(\Phi(w)=e^{-w^2/2}+O(|w|^\alpha)\) near zero, such that
\begin{equation}\label{eq:central}
 \left|\int_\R\frac{\Phi(w)^n-e^{-nw^2/2}}{w^2}\,dw
       +\kappa n^{-J}\int_\R\Phi(w)^n\,dw\right|\le\sigma^{-25n}.
\end{equation}
The inverse Fourier transform satisfies
\begin{align}
 \check\Phi(y)&\ge c\big[e^{-y^2/2}+\kappa\av y^{-\alpha-1}\big],
                    \label{eq:lower}\\
 |\mathcal F^{-1}[m(w)w^\ell\Phi(w)](y)|
       &\le C\big[\av y^{-B}+\kappa\av y^{-\alpha-\ell-1}\big],
                    \label{eq:upper}
\end{align}
where \(m=1\) for \(\ell=0\). For \(\ell=2\) the bound holds
for every real \(m\) with \(\|m\|_{C^B([-W,W])}\le1\).
\end{lemma}

The third lemma corrects the entire sequence of residuals on one
interval centered at \(\pi/2\). We will apply it to \(z_q(0)\),
which may vary with \(\sigma\).

\begin{lemma}[Side interval]\label{lem:side}
There are \(C_B>0\) and \(\sigma_B>1\) such that for every
\(\sigma\ge\sigma_B\) the following holds. Let \((z_q)_{q\in\Z}\)
be any complex sequence with \(z_0=1\) and \(|z_q|\le1\), and let
\((r_n)_{n\ge1}\) be any real sequence with \(|r_n|\le\sigma^{-9n}\).
There is a continuous \(G\colon\R\to\C\) supported on \([-1,1]\)
with \(|\check G(y)|\le C_B\av y^{-B}\) such that
\begin{equation}\label{eq:side}
 \Re{\int_{-1}^1 \epsilon^n G(w)^n
       \sum_{q\in\Z}\frac{z_q^n}{(\pi/2+2\pi q+w/\sigma)^2}\,dw}=r_n
          \qquad(n\ge1).
\end{equation}
\end{lemma}

\subsection{Proof of Theorem~\ref{thm:law}}\label{sec:proof}
\begin{proof}
We choose the laws \(\nu_v\) and constant \(c_D\) from
Lemma~\ref{lem:returns}, take the corresponding \(\Phi\) from
Lemma~\ref{lem:central}, and set \(F(v)=\Phi(\sigma v)\).
Since all three estimates hold for every sufficiently large
\(\sigma\), we may work at one common scale throughout.

\smallskip
\noindent\emph{Cancellation.}
By \eqref{eq:returns}, \(R_n(v)=D_\sigma n^{-J}+O(\sigma^{-125n})\)
on \([-d,d]\). Multiplying \eqref{eq:central} by \(\sigma\)
and using \(w=\sigma v\) gives
\[
 \int_\R\frac{F(v)^n-e^{-n\sigma^2v^2/2}}{v^2}\,dv
     =-D_\sigma n^{-J}\int_\R F(v)^n\,dv+O(\sigma^{1-25n}).
\]
The leading terms in \eqref{eq:split} cancel. Since \(|F|\le1\)
and \(d=W/\sigma\), we obtain
\[
 |I_n(\Psi_0)|\le C\left(\sigma^{1-25n}
             +\frac{W}{\sigma}\sigma^{-125n}\right),\qquad
 r_n=-\frac{\sigma}{2}I_n(\Psi_0),\qquad
 |r_n|\le\sigma^{-9n}.
\]
Indeed, after division by \(\sigma^{-9n}\) the bound on
\(|r_n|\) is at most \(C(\sigma^{-14}+W\sigma^{-116})=o(1)\)
for every \(n\ge1\). Thus one \(\sigma\) suffices, and
Lemma~\ref{lem:side} with \(z_q=z_q(0)\) supplies one \(G\)
for the entire sequence. Writing
\(G_\sigma(v)=\epsilon G(\sigma(v-\pi/2))\), supported in
\((\pi/4,3\pi/4)\), we substitute \(w=\sigma(v-\pi/2)\) in
\eqref{eq:side} to obtain
\[
 \Re{\int_{\pi/4}^{3\pi/4}G_\sigma(v)^n
      \sum_{q\in\Z}\frac{z_q(0)^n}{(2\pi q+v)^2}\,dv}
      =r_n/\sigma\qquad(n\ge1).
\]
The full contribution from the class \(u+\Z\) is therefore
\[
 f_u(v)=F(v)\nu_v(u)+\nu(u)\big[G_\sigma(v)+\overline{G_\sigma(-v)}\big],
\]
with the first term extended by zero. Since the three supports
are pairwise disjoint, taking the \(n\)-th power produces no mixed
terms. The symmetry \(z_{-q}(0)=\overline{z_q(0)}\) ensures that
the reflected interval contributes the same real integral
\(r_n/\sigma\). Adding the two contributions yields
\[
                 I_n(\Psi)=I_n(\Psi_0)+2r_n/\sigma=0
                 \qquad(n\ge1).
\]

\smallskip
\noindent\emph{Positive probabilities.}
Since \(f_u(-v)=\overline{f_u(v)}\), its coefficients \(p_{u+k}\)
are real. In the coefficient integral of Section~\ref{sec:bounds},
\eqref{eq:ratio} splits the central contribution into two terms,
while the side intervals give a conjugate pair. For \(x=u+k\)
and \(y=x/\sigma\), we obtain
\begin{equation}\label{eq:mass}
 p_x=\frac{\nu(u)}{\sigma}\left[
 \check\Phi(y)+\sigma^{-2}A^L\mathcal F^{-1}[M_u(w)w^2\Phi(w)](y)
       +2\epsilon\Re{e^{-\ii\pi x/2}\check G(y)}\right].
\end{equation}
With \(\nu(u)/\sigma\) factored out, we can compare the two
corrections directly with \(\check\Phi\). We apply \eqref{eq:upper} to
\(\ell=2\) and \(m=M_u/C_M\), then multiply the bound by \(C_M\).
Together with the estimate on \(\check G\) in Lemma~\ref{lem:side},
this bounds the sum of the absolute values of the corrections by
\[
 C\big\{\sigma^{-2}A^L
  [\av y^{-B}+\kappa\av y^{-\alpha-3}]
      +\sigma^{-4}\av y^{-B}\big\},
\]
where \(C\) is independent of \(u,\sigma,y\).
For \(|y|\le\sqrt{\log\sigma}\), the Gaussian term in
\eqref{eq:lower} is at least \(c\sigma^{-1/2}\) and the corrections
are \(o(\sigma^{-1/2})\). For larger \(|y|\) we use the power law
in \eqref{eq:lower}. Dividing by \(c\kappa\av y^{-\alpha-1}\)
bounds the relative error by
\[
 C\big[A^{L+J}(\log\sigma)^{-(B-\alpha-1)/2}
                       +\sigma^{-2} A^L\big]=o(1).
\]
Indeed the first term is \(O_{N,J}((\log\sigma)^{-9/4})\), since
\[
 L+J-\tfrac12(B-\alpha-1)
    =3j+\tfrac{11}{4}-\tfrac12(6j+10)=-\tfrac94.
\]
Thus the expression in brackets lies between \(\check\Phi(y)/2\)
and \(3\check\Phi(y)/2\) on every coset. By \eqref{eq:upper} with
\(\ell=0\), \(p_x\le C\nu(u)\sigma^{-1}\av y^{-\alpha-1}\).
The lower bound in \eqref{eq:lower} gives the corresponding
positive lower estimate. For fixed \(\sigma\), we have therefore proved
\[
 c_\sigma\nu(u)(1+|x|)^{-\alpha-1}
       \le p_x\le C_\sigma\nu(u)(1+|x|)^{-\alpha-1},
       \qquad c_\sigma>0 .
\]
Both bounds contain the same factor \(\nu(u)\), so positivity
holds even in classes of arbitrarily small mass. The upper bound
is summable, first over \(k\) and then over \(u\).

\smallskip
\noindent\emph{Fourier inversion.}
Since \(e^{-\ii uv}f_u(v)\) is continuous and vanishes near
the endpoints of \([-\pi,\pi]\), it extends to a continuous
periodic function with Fourier coefficients \(p_{u+k}\).
Absolute convergence and Fourier uniqueness \cite[Ch.~2]{SS}
therefore yield
\[
 \sum_k p_{u+k}e^{\ii v(u+k)}=f_u(v).
\]
Setting \(v=0\) recovers the prescribed class mass
\(\sum_kp_{u+k}=\nu(u)\), so the total mass is one. For \(v\in[-\pi,\pi]\), multiplying by \(e^{2\pi\ii qu}\) and summing over \(u\)
recovers \(\Psi(2\pi q+v)\). Thus the law \(\Pr\{Y=x\}=p_x\)
has the characteristic function we constructed.

\smallskip
\noindent\emph{Verification of the conclusions.}
The upper bound gives finite absolute moments of every nonnegative
order below \(\alpha\). At order \(\alpha\) the lower bound on the
class \(u=0\) alone gives a divergent harmonic series.
For \(X=Y/\sigma\), the characteristic function near zero satisfies
\[
 \varphi(t)=\Psi(t/\sigma)=F(t/\sigma)
          =e^{-t^2/2}+O_\sigma(|t|^\alpha).
\]
The central profile makes \(\varphi\) real near zero. Moreover,
\(\E|X|^{\alpha-1}<\infty\) permits differentiation under the
expectation through order \(\alpha-1\), so
\(\varphi\in C^{\alpha-1}\). Comparing Taylor coefficients now
identifies \(\varphi^{(k)}(0)=\ii^k\E X^k\) with the corresponding
Gaussian derivatives, proving \textup{(iii)}.

In particular, \(X\) has mean zero. Any center of symmetry would
equal this mean, making \(\varphi\) real everywhere. The nonreal
value \(\varphi(2\pi\sigma q)=z_q(0)\) from Lemma~\ref{lem:returns}
therefore proves asymmetry. Finally, \eqref{eq:absolute} and \eqref{eq:In} give
\[
 \E|S_n|-\sqrt{2n/\pi}=-\frac{I_n(\Psi)}{\pi\sigma}=0
 \qquad(n\ge1).
\]
\end{proof}

\section{The central and side intervals}\label{sec:local}

In \eqref{eq:split}, the distant intervals contribute
\(D_\sigma n^{-J}\int_\R F^n\) up to an exponentially small
error. To produce its negative near zero, we express both
integrals in \eqref{eq:central} as Laplace transforms. This
turns the factor \(n^{-J}\) into a convolution in the level
variable. A change of phase on a side interval then cancels
the remaining errors for all \(n\) at once.

\subsection{Inverse levels at the origin}
\begin{proof}[Proof of Lemma~\ref{lem:central}]
For an even profile \(0\le\Phi\le1\) nonincreasing on
\([0,\infty)\), write \(V_*(u)\) for the length of
\(\{w>0:\Phi(w)>e^{-u}\}\). We prescribe these lengths near zero.
Integration over levels gives
\[
 \int_\R\frac{\Phi(w)^n-e^{-nw^2/2}}{w^2}\,dw
 =2n\int_0^\infty e^{-nu}\left[(2u)^{-1/2}-1/V_*(u)\right]\,du ,
 \quad
 \int_\R\Phi^n=2n\int_0^\infty e^{-nu}V_*(u)\,du .
\]
The singular weight in the first identity causes no difficulty
because the two intervals at level \(u\) start at zero. Their
indicators differ only between the endpoints, where the integral
of the absolute difference against \(dw/w^2\) is
\(\big|1/V_*(u)-(2u)^{-1/2}\big|\). For the profile constructed
below, \(V_*(u)\sim\sqrt{2u}\) at zero and \(V_*\) is
nondecreasing. The bound is therefore \(O(u^{-1/2})\) near zero
and \(O(1)\) for \(u\ge1\), which justifies Fubini's theorem
after multiplication by \(e^{-nu}\). The second identity follows
directly from Tonelli's theorem.

By \eqref{eq:gamma}, convolution with
\(u^{J-1}/\Gamma(J)\) on \(u>0\) multiplies a Laplace transform by
\(n^{-J}\). To cancel the two terms in \eqref{eq:central}, we solve
\begin{equation}\label{eq:volterra}
 \frac1{V(u)}-\frac1{\sqrt{2u}}
       =\frac{\kappa}{\Gamma(J)}\int_0^u(u-s)^{J-1}V(s)\,ds .
\end{equation}

For \(V(s)\) of order \(\sqrt{s}\), the right side has order
\(\kappa u^{J+1/2}\). Relative to \(1/\sqrt{2u}\) the change
is of order \(\kappa u^{J+1}\). Put \(\beta=J+1\) and
\(V(u)=\sqrt{2u}\,H_0(\kappa u^\beta)\). Then
\[
 H_0(z)=\left[1+\frac{2z}{\Gamma(J)}
       \int_0^1(1-r)^{J-1}r^{1/2}H_0(zr^\beta)\,dr\right]^{-1}.
\]
Let \(a_J=2\Gamma(3/2)/\Gamma(J+3/2)\).
On \(|z|\le r_{\rm inv}\) with \(r_{\rm inv}a_J\le1/8\), consider the closed ball
\(\|H_0-1\|_\infty\le1/2\) in the disk algebra. The denominator
differs from one by at most \(3/16\). Hence the right side maps
the ball into itself with Lipschitz constant at most
\(r_{\rm inv}a_J(1-3/16)^{-2}<1\).
The fixed point is real on the real axis, with \(H_0(0)=1\) and
\(H_0'(0)=-a_J\).

To recover the profile we invert \(s=V(u)^2/2\). Writing
\(u=s\Xi(\kappa s^\beta)\) reduces the inversion to
\(\Xi(z)H_0(z\Xi(z)^\beta)^2=1\). By the implicit function
theorem this equation has an analytic branch with
\(\Xi(0)=1\) and \(\Xi'(0)=2a_J\).
For small \(z\ge0\), \(\Xi(z)\ge1\) and \(\Xi'(z)>0\), so
\(s\mapsto s\Xi(\kappa s^\beta)\) is increasing.
We keep this inverse unchanged up to \(s=T_\sigma\), then
cut off the resulting profile. Let \(\vartheta\) be smooth and
nonincreasing, equal to one through \(1\) and zero from \(2\)
onwards. With \(s=w^2/2\) we set
\[
 \Phi(w)=\vartheta(s/T_\sigma)\exp[-s\Xi(\kappa s^\beta)]\quad(s\le2T_\sigma)
\]
and set \(\Phi=0\) elsewhere. The support lies in \([-W,W]\) since \(2\sqrt{T_\sigma}=W\).
The argument of \(\Xi\) stays on the local branch because
\(\kappa(2T_\sigma)^\beta=O(\sigma^{-2}\log\sigma)\).
For \(0<u\le0.9T_\sigma\), the inverse level satisfies
\(s=u/\Xi(\kappa s^\beta)\le u<T_\sigma\). The cutoff is one
there, so \(V_*(u)=V(u)\). The error on substituting \(V_*\) in
\eqref{eq:volterra} vanishes throughout this range, since the
integral uses only earlier levels. For \(u>0.9T_\sigma\),
monotonicity and the support bound imply
\(V_*(u)\asymp\sqrt{T_\sigma}\). As \(V_*(s)\le\sqrt{2s}\),
the absolute error is at most \(C(1+u^{J+1/2})\).
Using half the exponent for decay on this range, we bound the error integral against
\(2ne^{-nu}\,du\) by
\[
 C e^{-0.45nT_\sigma}\int_0^\infty
       2ne^{-nu/2}(1+u^{J+1/2})\,du
 \le C_J e^{-0.45nT_\sigma}.
\]
The substitution \(v=nu/2\) makes the last bound uniform for
\(n\ge1\). Since \(T_\sigma=64\log\sigma\), this proves \eqref{eq:central}
for all sufficiently large \(\sigma\).

We can now read off the size of the loss at zero. For fixed
\(\sigma\), \(0\le\Phi(w)\le e^{-w^2/2}\) and
\(\Phi(x/\sqrt n)^n\to e^{-x^2/2}\). Dominated convergence gives
\(\sqrt n\int_\R\Phi^n\to\sqrt{2\pi}\). Since \(F(v)=\Phi(\sigma v)\),
the first integral in \eqref{eq:split} is asymptotic to
\(-D_\sigma\sqrt{2\pi}\,n^{-J-1/2}/\sigma\).

\smallskip
\noindent\emph{Positivity of the tail.}
Taylor expansion in \(\kappa\) yields
\[
 \Phi(w)=\vartheta(s/T_\sigma)
 \big[e^{-s}-c_J\kappa |w|^\alpha e^{-s}+\kappa^2 R_\kappa(w)\big],
 \qquad c_J=2^{-J-1}a_J>0.
\]
The remainder is the integral from \(0\) to \(1\) of
\[
 (1-r)s^{2\beta+1}e^{-s\Xi(z)}
       \big[s\Xi'(z)^2-\Xi''(z)\big],\qquad z=r\kappa s^\beta.
\]
Since \(2\beta\) is an integer, \(s^\beta=2^{-\beta}|w|^{2\beta}\) is polynomial on each half-line.
The remainder vanishes to order \(4\beta+2>\alpha+2\) at zero.
Each fixed one-sided derivative is bounded by a polynomial in
\(|w|\) times \(C e^{-0.9s}\). These bounds are uniform in \(\sigma\)
and persist after multiplication by the cutoff.

To prove \eqref{eq:upper} we multiply by \(m(w)w^\ell\) and
integrate by parts. The cutoff Gaussian allows \(B\) integrations
on the whole line. For the other terms we integrate
\(\alpha+\ell+1\) times on each half-line. All boundary terms
at zero below derivative order \(\alpha+\ell\) vanish, while the
remaining boundary terms and derivative integrals are uniformly
bounded. A direct integral bound suffices for \(|y|\le1\).

For the lower bound \eqref{eq:lower} we remove the cutoff from
the first two terms. The errors have derivatives through order \(\alpha+1\) of \(L^1\)
norm \(O(e^{-T_\sigma/2})\). Together with the remainder they contribute
\(O((e^{-T_\sigma/2}+\kappa^2)\av y^{-\alpha-1})\) after inversion.
For \(f(w)=|w|^\alpha e^{-w^2/2}\), the jump in \(f^{(\alpha)}\)
at zero is \(2\alpha!\). Integrating by parts \(\alpha+1\) times
on each half-line isolates this jump. One more integration bounds
the remainder, yielding
\[
 \check f(y)=(-1)^{(\alpha+1)/2}\frac{\alpha!}{\pi}|y|^{-\alpha-1}
             +O(|y|^{-\alpha-2})\quad(|y|\ge1).
\]
Since \(\alpha=4j+5\), the leading coefficient is negative.
Thus \(-c_J\kappa\check f\) gives the required positive tail outside
a fixed compact interval. The error is smaller since
\(e^{-T_\sigma/2}=o(\kappa)\). On the compact interval the Gaussian has a
positive minimum and the perturbation is \(O(\kappa)\).
\end{proof}

\subsection{One phase correction for all times}
\begin{proof}[Proof of Lemma~\ref{lem:side}]
We vary the speed of a phase on a short interval. For constant
weights the change in the \(n\)-th integral selects the
\(n\)-th sine coefficient.
We bound the error from the varying weights in a norm that sums
over all \(n\).

Write \(\lambda_q=\pi/2+2\pi q\), \(b_q=\lambda_q^{-2}\) and \(\delta_q=(\sigma \lambda_q)^{-1}\).
The term \(q=0\) dominates all other translates. Indeed,
\(z_0=1\), \(|z_q|\le1\) and \(|\lambda_q|\ge3\pi|q|/2\) for \(q\ne0\).
For the Riemann zeta function,
\(\zeta(2)=\sum_{m\ge1}m^{-2}=\pi^2/6\)
\cite[Eqs.~(25.2.1), (25.6.1)]{DLMF}. Hence
\[
 c_n=\Re{\sum_q b_qz_q^n}\ge\frac4{\pi^2}-\frac{8\zeta(2)}{9\pi^2}
   =\frac4{\pi^2}-\frac4{27}=:c_*>0.
\]
Take a smooth nondecreasing step \(\Theta\) from zero to one on \([-1/16,1/16]\), constant outside, and set
\[
 g_{\rm out}(t)=\Theta(t+3/4)-\Theta(t-3/4),\qquad
 g_{\rm in}(t)=\Theta(t+1/4)-\Theta(t-1/4).
\]
The outer window confines the phase to \((-1,1)\) and equals
one on the support of the inner window, where we vary the speed.
We choose \(\Omega=4\pi K_0\) with \(K_0\) a positive integer.
Since the translates of \(g_{\rm in}\) by multiples of \(1/2\)
telescope to one, we have
\(\int g_{\rm in}(t)e^{\ii m\Omega t}\,dt=\tfrac12\one_{m=0}\)
for every \(m\in\Z\).

Put \(B_+=B+1\). For a real sequence \(a\) with
\(\|a\|_{B_+}=\sum_{n\ge1}(1+n)^{B_+}|a_n|\le r_{\rm s}\),
we change the speed through the map \(t\mapsto w_a(t)\) defined by
\[
 U_a(t)=\Omega^{-1}g_{\rm in}(t)\sum_{n\ge1}a_n\sin(n\Omega t),\qquad
 w_a(t)=t+U_a(t),\qquad G_a(w_a(t))=g_{\rm out}(t)e^{\ii \Omega t}.
\]
Choose \(r_{\rm s}>0\) so small that \(\|U_a'\|_\infty\le1/2\) for every \(K_0\).
Since \(w_a\) fixes a neighborhood of each endpoint, \(G_a\)
has compact support in \((-1,1)\). Differentiating the inverse
bounds \(\|G_a\|_{C^B}\) by \(C_{B,K_0}\), so \(B\) integrations
by parts yield the asserted decay of \(\check G_a\).

Let \(M_n(a)\) be the left side of \eqref{eq:side} for \(G_a\),
divided by \(\epsilon^n\). Substituting \(w=w_a(t)\) leaves the
oscillation \(e^{\ii n\Omega t}\) unchanged, so \(a\) enters
only through the Jacobian and the weight,
\[
 M_n(a)=\Re{\sum_q b_q z_q^n
        \int_{-1}^1 g_{\rm out}(t)^n e^{\ii n\Omega t}
          \frac{w_a'(t)}{(1+\delta_qw_a(t))^2}\,dt} .
\]
If all \(\delta_q\) were zero, orthogonality on the support of \(g_{\rm in}\)
would give \(M_n(a)-M_n(0)=nc_na_n/4\) exactly.
We bound \(M_n(0)\) by choosing \(\Omega\) large and the error in
this identity by choosing \(\sigma\) large.

To bound \(M_n(0)\), we separate the region where \(g_{\rm out}\)
stays away from zero from the region where its \(n\)-th power
decays exponentially. We split each integral with a smooth function
of \(g_{\rm out}\) that equals one above \(3/4\) and zero below
\(1/2\). On the support of this cutoff we integrate by parts
\(B_++2\) times using
\[
 (g_{\rm out}^n e^{\ii n\Omega t})'=n\Omega\bigl(\ii+g_{\rm out}'/(\Omega g_{\rm out})\bigr)g_{\rm out}^n e^{\ii n\Omega t}.
\]
The factor in parentheses has modulus at least one, and its
derivatives and those of \((1+\delta_qt)^{-2}\) are uniformly bounded
there. This part is \(O_{B_+}((n\Omega)^{-B_+-2})\).
On the remaining part, one integration by parts against
\(e^{\ii n\Omega t}\) suffices because \(g_{\rm out}\le3/4\).
Its contribution is \(O((3/4)^{n-1}/\Omega)\). Summing the two
bounds with weights \(b_q\) yields
\(|M_n(0)|\le C_{B_+}/(\Omega n^{B_++2})\) uniformly in \(K_0\).

For two sequences \(a,d\), put \(V=U_a-U_d\).
The identity
\[
 \frac{w_a'}{(1+p w_a)^2}-\frac{w_d'}{(1+p w_d)^2}
 =\left(\frac{V}{(1+p w_a)(1+p w_d)}\right)'
\]
reduces the difference of moments to a single integration by parts.
The quotient vanishes off the plateau of \(g_{\rm out}\). Since
\(-\ii n\Omega\int e^{\ii n\Omega t}V(t)\,dt=n(a_n-d_n)/4\), we get
\begin{align*}
 \frac{M_n(a)-M_n(d)}{n}
 &=\frac{c_n}{4}(a_n-d_n)
   +\Re{\sum_q(-\ii\Omega)b_q z_q^n\int e^{\ii n\Omega t}E_q(t)\,dt},\\
 E_q&=V\left(\frac1{(1+\delta_q w_a)(1+\delta_q w_d)}-1\right).
\end{align*}

For functions of period two we use
\(\widehat f(k)=\tfrac12\int_{-1}^1 f(t)e^{-\pi\ii kt}\,dt\)
and the norm
\(\|f\|_{\mathcal W_{B_+}}=\sum_{k\in\Z}(1+|k|)^{B_+}|\widehat f(k)|\).
The weight is submultiplicative, so products are bounded in this
norm. In particular, the sine series yields
\(\|V\|_{\mathcal W_{B_+}}\le C_{B_+,K_0}\|a-d\|_{B_+}\).
To apply the norm to \(E_q\), we replace \(t\) in \(w_a,w_d\)
by \(tg_{\rm out}(t)\). This makes the maps periodic without
changing \(E_q\), since \(g_{\rm out}=1\) wherever \(V\ne0\).
The modified maps have norm at most \(C_{B_+,K_0}\), so for large
\(\sigma\) the bound \(|\delta_q|\le1/\sigma\) permits us to expand
both reciprocals in geometric series. We obtain
\(\|E_q\|_{\mathcal W_{B_+}}\le C_{B_+,K_0}\sigma^{-1}\|a-d\|_{B_+}\).

Since \(\Omega=4\pi K_0\), the error integral at time \(n\)
is \(2\widehat E_q(-4K_0 n)\). These indices are distinct and
\(1+n\le1+4K_0 n\), so the norm controls the sum over all
\(n\) at once. Summing next over \(q\) shows that the map
\[
 \mathcal T(a)_n=a_n+\frac{4}{nc_n}\bigl(r_n/\epsilon^n-M_n(a)\bigr)
\]
has Lipschitz constant at most \(C_{B_+,K_0}/\sigma\).
Also \(\|\mathcal T(0)\|_{B_+}\le C_{B_+}(\Omega^{-1}+\sigma^{-5})\)
since \(|r_n|/\epsilon^n\le\sigma^{-5n}\).
We first choose \(K_0\) so that the term in \(\Omega^{-1}\) is at
most \(r_{\rm s}/4\). For all sufficiently large \(\sigma\), the
remaining term is at most \(r_{\rm s}/4\) and the Lipschitz constant
is at most \(1/2\). For each admissible pair of sequences
\((z_q)\) and \((r_n)\), the fixed point gives one \(G\) solving
all the equations. The constants \(C_B\) and \(\sigma_B\) depend
only on \(B\).
\end{proof}

\section{From a power law to the return frequencies}\label{sec:residue}

It remains to construct the distant returns. To prove Lemma~\ref{lem:returns}, we
build the law modulo one from independent jumps with denominators
\(b^s\). Throughout Sections~\ref{sec:residue}--\ref{sec:coeff}
we write \(b=5\). Powers of \(b\) record the depth of a residue,
and \(1/(b-1)=1/4\) is the size of the last-digit correction
in Appendix~\ref{sec:adic}.

We choose the jump rates to decrease geometrically with depth. Put
\[
 a=2\log b,\quad p=a/J,\quad \rho=e^{-p},\quad
 C_\rho=(1-\rho)^{-1}+1/4 .
\]
Thus \(\rho^J=b^{-2}\).
We use the residue description of the \(5\)-adic integers
from Gouv\^ea \cite{Gou} and Brillinger \cite[\S2.1]{Bril}.
Each \(y\in\Z_b\) records compatible residues modulo \(b^s\),
\(s\ge1\) (Appendix~\ref{sec:adic}). Write \(E=\Z_b^\times\)
for the units, whose first residue is nonzero. Let \(\omega\) be the
probability uniform on the units at each depth. With \([y]_{b^s}\)
the least nonnegative residue, set \(\chi_s(y)=e^{2\pi\ii[y]_{b^s}/b^s}\).

For a probability \(\eta\) on \(E\) define
\begin{equation}\label{eq:Z}
 Z(y)=\sum_{s\ge1}\rho^{s-1}\int_E(1-\chi_s(yu))\,d\eta(u)
                \qquad(y\in\Z_b).
\end{equation}
At each depth \(s\ge1\) we take a Poisson number of jumps of
mean \(A\rho^{s-1}\), each distributed as \([U]_{b^s}/b^s\)
for a fresh draw \(U\sim\eta\). All counts and draws are
independent. Because the total rate \(A/(1-\rho)\) is finite,
only finitely many jumps occur almost surely. Their sum modulo
one has law \(\nu\) with \(\widehat\nu(q)=\exp[-A Z(q)]\)
by the Poisson generating function.

At frequency \(q=b^gm\), \(g\ge0\), all jumps at depths \(s\le g\)
contribute phase one. Reindexing the remaining depths yields
\(Z(b^gm)=\rho^gZ(m)\). Thus the \(n\)-th power at this frequency
is \(\exp[-An\rho^gZ(m)]\), while the weight at the interval
center is \(b^{-2g}m^{-2}=(\rho^g)^Jm^{-2}\). The same scale
\(\rho^g\) now appears in both factors.

On \(E\), the first term of \eqref{eq:Z} gives
\(\Re{Z}\ge1-\cos(2\pi/b)>1/2\). A prime on a sum over \(m\)
restricts it to signed integers prime to \(b\). For \(g\in\Z\) let
\[
 w_{gm}(z)=
 \begin{cases}
  \tfrac12[(m+b^{-g}z)^{-2}+(m-b^{-g}z)^{-2}],&g\ge0,\\
  m^{-2},&g<0 .
 \end{cases}
\]
Each nonzero integer has a unique representation \(q=b^gm\)
with \(g\ge0\) and \(b\nmid m\), so its weight in
\eqref{eq:returns} is \(b^{-2g}w_{gm}(z)\).
To see the effect of the geometric spacing, replace \(An\) by
a continuous variable \(t>0\) and set \(z=0\). Multiplication
by \(t^J\) then turns each term into
\(m^{-2}(t\rho^g)^J e^{-t\rho^g Z(m)}\).
Replacing \(t\) by \(t/\rho\) shifts \(g\) to \(g-1\), which
is a bijection once we include the scales \(g<0\). The next
lemma chooses \(\eta\) to cancel the resulting oscillations in
\(\log t\). At \(t=An\) we can discard the added scales with
only an exponentially small error.

\begin{lemma}[Power law]\label{lem:power}
For every sufficiently large real \(J\) there exist a law \(\eta\)
with continuous density at least \(1/4\) relative to \(\omega\),
constants \(c_D,r_*>0\), and functions \(Z_g(m,\cdot)\) indexed
by \(g,m\in\Z\) with \(b\nmid m\), such that \(Z(m)\) is nonreal
for some such \(m\) and
\begin{equation}\label{eq:power}
 \sum_{g\in\Z} b^{-2g}\sum_m' w_{gm}(z)
        \exp[-t\rho^g Z_g(m,z)]=c_Dt^{-J}\qquad(t>0,\ |z|<r_*).
\end{equation}
On this disk the functions \(Z_g(m,z)\) are even and analytic,
\(Z_g(m,0)=Z(m)\), and \(\Re{Z_g}\ge1/4\).
There are masses \(\beta_z(u)\) on \(H\), even and analytic in
\(z\), real for real \(z\), of total mass zero, with
\begin{align}
 \widehat\beta_z(b^gm)&=\rho^g[Z_g(m,z)-Z(m)]\quad(g\in\Z_{\ge0},\ b\nmid m),\label{eq:beta}\\
 |\beta_z(u)|&\le C|z|^2 P(u),\qquad
 P(u)=(\rho/b)^{\cond(u)},\quad \cond(u)=\min\{s\in\Z_{\ge0}:b^s u=0\text{ in }H\}.
 \label{eq:conductor}
\end{align}
\end{lemma}

\begin{proof}[Proof of Lemma~\ref{lem:returns} from Lemma~\ref{lem:power}]
Take \(\eta\) from Lemma~\ref{lem:power} and form the Poisson sum
above. The masses \(\beta_z\) adjust the rates when the
frequency moves away from an interval center. To make this
adjustment, start with the signed measure
\[
 \nu_v=\nu*\exp_*(-A\beta_{v/(2\pi)}),\qquad
 \exp_*(\mu)=\delta_0+\sum_{k\ge1}\mu^{*k}/k! .
\]
There are at most \(b^s\) residues of conductor \(s\), so
\(\sum_u P(u)\le\sum_{s\ge0}\rho^s<\infty\).
By \eqref{eq:conductor} the series converges absolutely in
total variation. Since \(\beta_z\) has total mass zero and
\(\beta_0=0\), each \(\nu_v\) has total mass one and \(\nu_0=\nu\).

Taking Fourier transforms converts convolution to multiplication.
By \eqref{eq:beta}, for \(g\ge0\) and \(b\nmid m\),
\[
 z_{b^gm}(v)=\widehat\nu(b^gm)\exp[-A\widehat\beta_{v/(2\pi)}(b^gm)]
           =\exp[-A\rho^gZ_g(m,v/(2\pi))].
\]
For a unit \(m\) with \(\Im{Z(m)}\ne0\), we have
\(0<A\rho^g|\Im{Z(m)}|<\pi\) for all sufficiently large \(g\).
Thus \(z_{b^gm}(0)\) is nonreal.
At \(t=An\) the terms of \eqref{eq:power} with \(g\ge0\) give
the left side of \eqref{eq:returns}. The others are bounded by
\[
 C\sum_{k\ge1}b^{2k}e^{-t\rho^{-k}/4}\le C'e^{-t/8}\quad(t\ge1),
\]
by retaining half the exponential in the sum at \(t=1\).

To prove positivity we compare the change at each residue
with its own mass. We first show that, uniformly for \(A\ge1\),
\begin{equation}\label{eq:poisson}
             c A^{-J/2}P(u)\le\nu(u)\le C A P(u).
\end{equation}
Each primitive residue at depth \(s\) has jump probability
comparable to \(b^{-s}\) because the continuous density of
\(\eta\) is bounded above and below. To reach \(u\) with
\(\cond=\cond(u)>0\), the largest occupied depth must be some
\(s\ge\cond\). The probability of this event is at most
\(A\rho^{s-1}\). Given the counts and all jumps except one at
that depth, the probability of reaching \(u\) is at most \(Cb^{-s}\). Summing
over \(s\ge\cond\) proves the upper bound. For \(\cond=0\) it
follows from \(\nu(0)\le1\).

For the lower bound let \(s_*=1+\lceil p^{-1}\log A\rceil\),
so \(\rho\le A\rho^{s_*-1}\le1\). If \(\cond>s_*\), the event
of one jump at \(\cond\) and none above has probability at least
\(c A\rho^{\cond-1}\). Whatever the sum of the shallower jumps,
the required residue is primitive and has probability at least
\(cb^{-\cond}\). If \(\cond\le s_*\), two jumps at \(s_*\) and none
above suffice. This event has probability bounded below for fixed
\(J\). Every residue has at least \((b-2)b^{s_*-1}\) ordered
decompositions into two units modulo \(b^{s_*}\), so its mass is at
least \(c b^{-s_*}\asymp A^{-J/2}\). This proves \eqref{eq:poisson}.

The same weight controls convolution. Since
\(\max(\cond(w),\cond(u-w))\ge \cond(u)\), at least one of
\(P(w),P(u-w)\) is at most \(P(u)\). Hence
\(P*P\le2P\sum_u P(u)\), so convolution is bounded in the norm
\(\|\mu\|_P=\sup_u|\mu(u)|/P(u)\).
Equations~\eqref{eq:conductor} and \eqref{eq:poisson} now imply
\[
 \|\nu_v-\nu\|_P\le C A^2|v|^2\qquad(|v|\le c_1 A^{-1/2}).
\]
The same convolution estimate and \eqref{eq:conductor} give
locally uniform convergence of the exponential series in this
norm for complex \(v\). After division by the lower bound in
\eqref{eq:poisson}, the quadratic estimate above removes the
singularity at \(w=0\) in \eqref{eq:ratio} and bounds \(M_u\)
uniformly on \(|w|\le c_1\sigma A^{-1/2}\).
For large \(\sigma\) this disk contains every unit disk centered
on \([-W,W]\). Cauchy's estimates therefore give
\(\|M_u\|_{C^B([-W,W])}\le C_M\) uniformly in \(u,\sigma\).
For real \(w\) in this interval, strict positivity follows
from \eqref{eq:ratio} and \(\sigma^{-2}A^L W^2=o(1)\).
\end{proof}
The remaining task is Lemma~\ref{lem:power}. We first construct
\(\eta\) so that \eqref{eq:power} holds at \(z=0\). We then extend
the identity to a neighborhood of zero and construct the
corresponding masses \(\beta_z\).

\section{The harmonic equations}\label{sec:harmonics}

\noindent\emph{Proof of Lemma~\ref{lem:power}
(Sections~\ref{sec:harmonics}--\ref{sec:coeff}).}
At the centers of the return intervals (\(z=0\)), the geometric
spacing turns \eqref{eq:power} into a periodicity problem. We
compute the Fourier coefficients of the periodic factor to see
which values of \(Z\) we need to prescribe. On \(E\) we use the
principal logarithm and write
\[
 h(y)=p^{-1}\log(Z(y)/C_\rho),\qquad
 s_\xi=-a+2\pi\ii\xi,\qquad F_k=\sum_m' m^{-2}e^{s_k h(m)}
                     \quad(k\in\Z).
\]
Let \(D(t)\) be the left side of \eqref{eq:power} at \(z=0\).
The lower bound on \(\Re{Z}\) ensures absolute and locally uniform
convergence for \(t>0\). Since \(\rho^J=b^{-2}\), shifting the
summation index \(g\) by one shows that \(e^{Jr}D(e^r)\) has
period \(p\). Its \(k\)-th Fourier coefficient is
\begin{equation}\label{eq:mellin}
 \frac{\Gamma(J-2\pi\ii k/p)}{p}
          C_\rho^{-J+2\pi\ii k/p} F_k .
\end{equation}
To compute it we translate \(r\) by \(-pg\) in the term at scale
\(g\). The translated periods tile the line, and the lower bound
on \(\Re{Z}\) makes the resulting integral absolutely convergent.
Substitution of \(e^r\) then reduces the integral to the gamma
integral, whose formula for positive rates extends by analyticity
to the right half-plane. The gamma function has
no zeros \cite[\S5.2(i)]{DLMF}. Hence the periodic factor is a
positive constant precisely when
\begin{equation}\label{eq:target}
         F_0=\lambda>0,\qquad F_k=0\quad(k\ne0).
\end{equation}
Fourier uniqueness then gives \(c_D=\Gamma(J)C_\rho^{-J}\lambda/p\).

If all \(h(m)\) were real, the \(F_k\) would be the Fourier
coefficients, up to sign, of the positive atomic measure
\[
 \sum_m' m^{-2}e^{-a h(m)}\,\delta_{h(m)\bmod 1}
\]
on the circle. Equation~\eqref{eq:target} would make this measure
\(\lambda\) times uniform measure, which has no atoms.

Complex values of \(h\) resolve this obstruction by letting
different grids control different harmonics. We choose groups
of integers \(m\) for which
\(\Re{h(m)}\) forms a nearly equally weighted grid modulo one.
An exact grid of \(n\) equally weighted points cancels all modes
\(0<|k|<n\). Giving its points a common imaginary part \(-v\)
multiplies each term in \(F_k\) by
\(e^{-\ii s_k v}=e^{\ii av}e^{2\pi kv}\).
As we increase \(v\) from one grid to the next, the finer grid
can therefore dominate before the first uncancelled positive
mode of the coarser one. The opposite integers handle the
negative modes. We then correct the remaining errors by small
displacements of the grid points.

\subsection{Scales}
Fix a sufficiently large power of two \(N\), then take
\(J\ge N^{200}\). Unless a subscript indicates dependence, the
constants in the grid estimates are independent of \(N,J,\ell\).
At level \(\ell\ge0\), the sites form a grid
with \(n_\ell\) points. We use \(q_\ell\) character depths to
adjust their values. Start with \(D_{-1}=0\).
\begin{center}
\small
\renewcommand{\arraystretch}{1.32}
\begin{tabular}{@{}ll@{}}
\hline
Grid and frequency & \(n_\ell=2^\ell N,\quad x_{\ell r}=r/n_\ell\ (0\le r<n_\ell),\quad k_\ell=n_\ell/64\)\\
Depth spacings & \(d_*=\lceil2000\log_b N\rceil,\quad e_*=\lceil20\log_b N\rceil\)\\
Number of depths & \((q_0,q_1,q_2)=(\lceil N^{1.02}\rceil,\lceil N^{.6}\rceil,\lceil N^{.2}\rceil),\quad q_\ell=1\ (\ell\ge3)\)\\
Site scale & \(M_\ell=b^{D_{\ell-1}+d_*}\)\\
First and last depths & \(H_\ell=D_{\ell-1}+2d_*,\quad D_\ell=H_\ell+(q_\ell-1)e_*\)\\
\hline
\end{tabular}
\end{center}
The sites have size comparable to \(M_\ell\). Since
\(b^{H_\ell}/M_\ell=b^{d_*}\), the other integers in their residue
classes have much smaller weights. In fact \(b^{-d_*}\le N^{-2000}\).
The choice \(J\ge N^{200}\) makes \(pD_2=o(1)\), so the weights
\(\rho^{s-1}\) at the first three levels are uniformly close to one.

For the uniform law \(\omega\), the character average
\eqref{eq:unit-average} gives \(Z=C_\rho\) on \(E\), hence \(h=0\).
Every \(F_k\) then has the same value
\[
 W_*=\sum_m' m^{-2}
     =2(1-b^{-2})\zeta(2)=\frac{8\pi^2}{25}.
\]
The factor two counts both signs and \(1-b^{-2}\) removes
multiples of \(b\). We place the sites near \(M_\ell b^{-x}\)
because \((M_\ell b^{-x})^{-2}e^{-a(U+x)}=M_\ell^{-2}b^{-2U}\).
Each sign of the ideal grid thus has total weight
\(W_\ell=n_\ell b^{-2U}/M_\ell^2\).
Choose \(U\) by \(W_0=W_*/2=4\pi^2/25\). Then \(U<0\) and \(|U|\ll\log N\).
Choose \(v_0\) an odd multiple of \(\pi/a\) within \(2\pi/a\) of
\((\log N)^2\). Set
\begin{equation}\label{eq:scales}
 L_\ell=\log(W_\ell/W_{\ell+1})
 =2[2d_*+(q_\ell-1)e_*]\log b-\log2,\qquad
 t_{\ell+1}=v_{\ell+1}-v_\ell=\frac{L_\ell}{2\pi k_\ell}.
\end{equation}
Before rounding and displacement, the two signs of the first grid give
\(2W_0\cos(av_0)=-W_*\) at mode zero, cancelling the leading
contribution of the unchanged integers. At \(k=k_\ell\),
\[
 W_\ell e^{2\pi k v_\ell}
       =W_{\ell+1}e^{2\pi k v_{\ell+1}} .
\]
Thus the next grid takes over at \(n_\ell/64\), well before
the first multiple of \(n_\ell\).

From the definitions, \(7900\log N\le L_\ell\le N^{1.1}\),
\(v_\infty=\lim v_\ell\le N^{.04}\), and
\begin{equation}\label{eq:tsize}
 \frac{t_\ell}{\log N}\asymp
 \begin{cases}
 N^{.02},&\ell=1,\\
 N^{-.4},&\ell=2,\\
 N^{-.8},&\ell=3,\\
 1/n_\ell,&\ell\ge4.
 \end{cases}
\end{equation}

\subsection{Nested sites}
We place each grid on a set of integers. Their sizes compensate
for the weight \(m^{-2}\), their residues preserve the earlier
levels, and the sine bound controls the first changes of density.
We need signed integers \(m_{\ell r}\) prime to \(b\), with distinct
absolute values within each grid, such that
\begin{align}
 |m_{\ell r}|&=M_\ell b^{-x_{\ell r}}(1+O(N^{-300})),\label{eq:sites}\\
 m_{\ell r}&\equiv m_{\ell-1,\lfloor r/2\rfloor}\pmod{b^{D_{\ell-1}}}
              \quad(\ell\ge1),\label{eq:parent}\\
 \sup_{\theta\in\R}\abs{\sum_{r<n_\ell}\sin(2\pi m_{\ell r}\theta)}
              &\ll\sqrt{N\log N}\qquad(\ell=1,2).\label{eq:sine}
\end{align}
The congruence \eqref{eq:parent} must fail at the next digit. For \(\ell\ge3\)
we also need \(Q_\ell\le4n_\ell^2\), where \(Q_\ell\) counts
ordered solutions of \(m_r+m_s=m_u+m_w\) on grid \(\ell\).

For integers \(0\le z<N^{10}\), set
\[
 \mathfrak d_{\ell r}(z)=b\big(\lfloor b^{d_*-x_{\ell r}}/b\rfloor+z\big)
                   +1+(r\bmod 2).
\]
A child is obtained by adding \(b^{D_{\ell-1}}\mathfrak d_{\ell r}(z)\)
to its parent, with parent zero at level zero. Thus the relative
error in \eqref{eq:sites} is \(O(N^{10}b^{-d_*})\).
For two siblings the increments, divided by \(b^{D_{\ell-1}}\),
are congruent to \(1\) and \(2\) modulo \(b\). Thus the parent
and its two children occupy three distinct classes modulo
\(b^{D_{\ell-1}+1}\). This separation depends only on their
differences and survives a common change of sign.

On the first three grids we take \(z=0\) and start with positive
sites. We choose a fair sign independently for each root and pass
it to all its descendants on these grids. This preserves the
separation \(\gg M_\ell/N\) between magnitudes on each grid.

To prove \eqref{eq:sine}, regard
\(\theta,b^{D_0}\theta,\ldots,b^{D_{\ell-1}}\theta\) as separate
circle coordinates. At any fixed point the contributions of the
roots are independent, centered and bounded by four in absolute
value. The probability that the absolute value of the sum exceeds
\(C_0\sqrt{N\log N}\) is therefore at most \(2\exp(-c C_0^2\log N)\).
Since the dimension is at most three, a net of mesh \(N^{-2004}\)
has polynomial size. A union bound covers both grids for a fixed
large \(C_0\), and the Lipschitz bound \(O(Nb^{d_*})\) makes the
error off the net \(O(N^{-3})\).

From level three on, we add a positive increment to each signed
parent, choosing the \(z\)'s independently and uniformly.
The size bound keeps the parents distinct modulo \(b^{D_{\ell-1}}\)
even up to sign, and makes every parent congruence arising from a
child relation an integer equality. Each parent quadruple has at
most 16 lifts. In any nontrivial lift some \(z\) has a nonzero
coefficient, so conditioning on the other choices leaves at most
one admissible value. Its probability is at most \(N^{-10}\).
Counting the trivial relations separately, we obtain
\[
 \E(Q_\ell\mid\text{earlier grids})
     \le 2n_\ell^2+16N^{-10}Q_{\ell-1}<4n_\ell^2.
\]
Here \(Q_2\le n_2^4\) suffices for the first step. The conditional
bound guarantees a suitable lift at every subsequent step.

\section{Prescribing values on the units}\label{sec:prescribe}

The sites \(m_{\ell r}\) chosen in Section~\ref{sec:harmonics}
tell us where to prescribe the rates. We now construct one
positive probability density for \(\eta\) that realizes all
these values simultaneously. To leave room for the harmonic
cancellation in Section~\ref{sec:discrete}, we allow any family
of displacements within the following bounds. We require
\begin{equation}\label{eq:prescribe}
 h(m_{\ell r})=h_{\ell r}=U+x_{\ell r}-\ii v_\ell+\delta_{\ell r},
 \qquad |\delta_{0r}|\le N^{-12},\quad
 |\delta_{\ell r}|\le N^{-12}/n_\ell\quad(\ell\ge1).
\end{equation}
The opposite sites take conjugate values. Write \(h_{\rm par}\) for
the parent's value, or zero at level zero. The required increments are
\[
 B_{\ell r}=C_\rho(e^{p h_{\ell r}}-e^{p h_{\rm par}}),
 \qquad B_\ell=\max_r|B_{\ell r}|.
\]
Since \(C_\rho p=1+O(p)\) and parent and child grid positions
differ by at most \(1/n_\ell\), integration along the segment gives
\begin{equation}\label{eq:B}
 B_0\ll(\log N)^2,\qquad
 B_{\ell r}=-\ii t_\ell+O(1/n_\ell+pN^{.05}t_\ell)\quad(\ell\ge1).
\end{equation}

We pair each character with its conjugate to keep the density
real. By linearity it suffices to compute the change from one
character. For \(b\nmid f\)
and \(s\ge2\), adding \(c_f\chi_s(-fu)\) to \(d\eta/d\omega\)
preserves its integral. The change in \(Z(y)\) on \(E\) is
\(-\rho^{s-1}c_f\lambda_s(y-f)\), where
\begin{equation}\label{eq:character}
 \lambda_s(y-f)=\int_E\chi_s((y-f)u)\,d\omega(u)=
 \begin{cases}
 1,& b^s\mid y-f,\\
 -1/4,& b^{s-1}\mid y-f,\quad b^s\nmid y-f,\\
 0,&\text{otherwise}.
 \end{cases}
\end{equation}
At equal depths this is \eqref{eq:unit-average}. At unequal
depths the frequency difference has a unit numerator at the higher
depth and averages to zero. Define the classes
\[
 \mathcal C_{\ell r}^\tau
   =\{y\in E:y\equiv\tau m_{\ell r}\pmod{b^{H_\ell-1}}\},
 \qquad \tau=\pm1 .
\]
They are disjoint at a given level and nested by \eqref{eq:parent}.

\begin{figure}[!ht]
\centering
\begin{tikzpicture}[x=1cm,y=1cm,every node/.style={font=\small,inner sep=1pt}]
 \node[anchor=east] at (-.8,0) {Residue modulo \(5\)};
 \node[anchor=east] at (-.8,-1.12) {Residue modulo \(25\)};
 \node[anchor=east] at (-.8,-1.62) {\(\lambda_2(y-7)\)};
 \node[anchor=east] at (-.8,-2.85) {Residue modulo \(125\)};
 \node[anchor=east] at (-.8,-3.35) {\(\lambda_3(y-32)\)};
 \node[ink] at (3.6,0) {\(\mathbf{2}\)};
 \foreach \x/\a/\b in {0/2/7,1.8/7/32,3.6/12/57,5.4/17/82,7.2/22/107}{
   \draw[black!48] (3.6,-.22)--(\x,-.88);
   \draw[black!48] (1.8,-1.86)--(\x,-2.61);
   \ifnum\a=7
     \draw[ink,thick] (3.6,-.22)--(\x,-.88);
     \draw[ink,thick] (1.8,-1.86)--(\x,-2.61);
     \node[ink] at (\x,-1.12) {\(\mathbf{\a}\)};
     \node[ink] at (\x,-2.85) {\(\mathbf{\b}\)};
     \foreach \y in {-1.62,-3.35} \node[ink] at (\x,\y) {\(+1\)};
   \else
     \node at (\x,-1.12) {\(\a\)};
     \node at (\x,-2.85) {\(\b\)};
     \foreach \y in {-1.62,-3.35} \node at (\x,\y) {\(-1/4\)};
   \fi
 }
\end{tikzpicture}
\caption{Two successive character averages in \eqref{eq:character}.
The second acts only within \(7\bmod25\), where the first
equals one. Its five values sum to zero, so the average on each
class modulo \(25\) stays fixed.}
\label{fig:refine}
\end{figure}
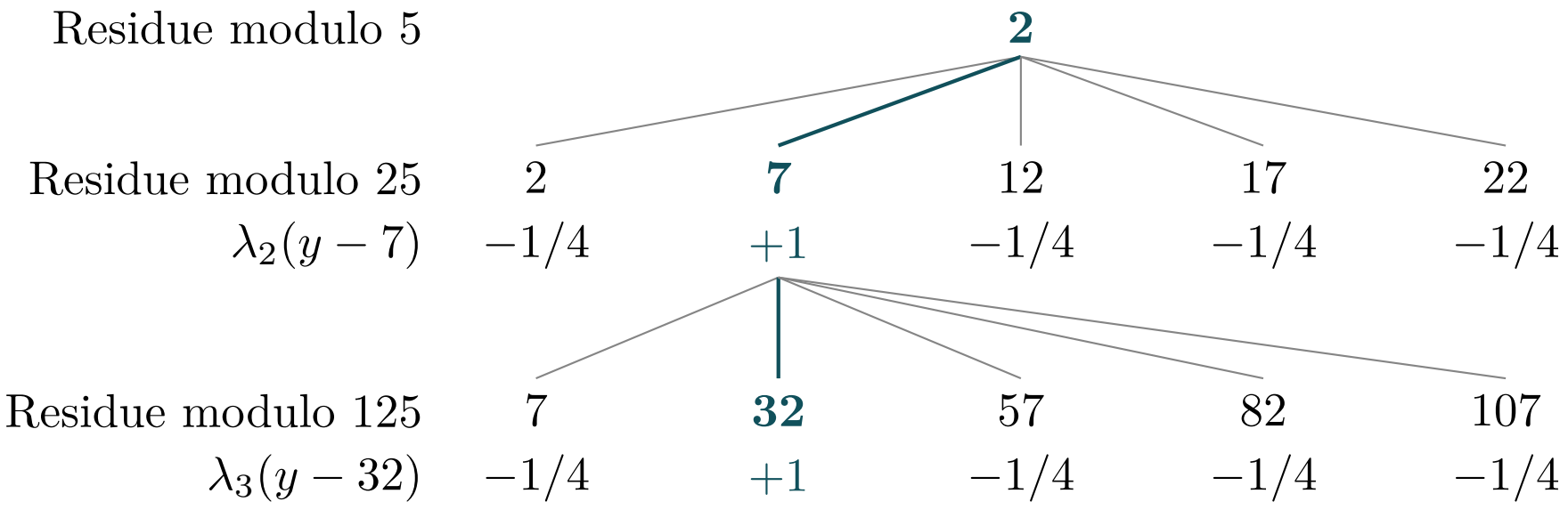

Figure~\ref{fig:refine} illustrates this nesting for two
successive character averages.

\subsection{The first three levels}
A character at depth \(s\) changes \(Z\) only on one class
modulo \(b^{s-1}\) by \eqref{eq:character}. The nested classes
therefore let us add the increments along each line of descent.
We must also keep the density positive. On the first three grids
we divide each increment among several depths and use a product
of positive factors. The sine bound \eqref{eq:sine} controls the
two grids whose increments are nearly imaginary.
For \(\ell=0,1,2\) put
\(I_\ell=\{H_\ell+ie_*:0\le i<q_\ell\}\),
\(\gamma=1/8\), and
\[
 A_{\ell r}=\frac{B_{\ell r}}{\gamma\sum_{s\in I_\ell}\rho^{s-1}},
 \qquad \Pi_\ell(u)=\prod_{s\in I_\ell}
    \left(1-2\Re{\sum_r A_{\ell r}\chi_s(-m_{\ell r}u)}\right).
\]
The contribution to the density is \(\gamma(\Pi_\ell-1)\).
Since \(pD_2=o(1)\), the denominator in \(A_{\ell r}\) is
comparable to \(q_\ell\). At level zero, the term subtracted
from one in each factor is \(O(N(\log N)^2/q_0)=o(1)\).
At levels one and two, \eqref{eq:tsize}, \eqref{eq:sine} and
\eqref{eq:B} bound it by
\(O((t_\ell\sqrt{N\log N}+1)/q_\ell)=o(1)\). Thus every factor
is positive.

A nonconstant product term of largest depth \(s\) has numerator
\[
 f=\sum_{\substack{h\in I_\ell\\h\le s}} a_h b^{s-h},\qquad
 a_h\in\{0\}\cup\{\pm m_{\ell r}:0\le r<n_\ell\},\qquad a_s\ne0.
\]
Thus \(b\nmid f\). For fixed \(s\) the numerators are distinct even
modulo \(b^{s-1}\). Indeed, at the largest power where two coefficients
differ, their difference is \(\gg M_\ell/N\) in absolute value.
After division by this power, all lower terms together contribute
\(O(M_\ell b^{-e_*})\).
The absolute numerators lie between \(M_\ell/10\) and
\(2M_\ell b^{s-H_\ell}<b^{s-1}/10\). Thus \(\Pi_\ell\) has mean one.

\begin{lemma}[Partial increments]\label{lem:partial}
For \(\ell=0,1,2\) and \(y\in\mathcal C_{\ell r}^+\), put
\[
 \lambda_{s,r}=\lambda_s(y-m_{\ell r}),\qquad
 c=\frac{\sum_{s\in I_\ell}\rho^{s-1}\lambda_{s,r}}
          {\sum_{s\in I_\ell}\rho^{s-1}} .
\]
The increment in \(Z(y)\) at level \(\ell\) is
\begin{equation}\label{eq:partial}
 c B_{\ell r}+O\big((1-c)B_\ell^2/q_\ell\big),\qquad -1/4\le c\le1.
\end{equation}
It equals \(B_{\ell r}\) when \(y\equiv m_{\ell r}\pmod{b^{D_\ell}}\).
\end{lemma}

\begin{proof}
Only the residue of \(y\) modulo \(b^{D_\ell}\) enters this
layer, so it suffices to take an integer representative.
The linear terms give \(cB_{\ell r}\). Fix the largest depth \(s\)
of a product term. By \eqref{eq:character} its numerator must be
congruent to \(y\) modulo \(b^{s-1}\) to contribute. The separation
just proved leaves at most one such numerator. If \(\lambda_{s,r}=1\),
the linear term with numerator \(m_{\ell r}\) already occupies
this residue, so no product of two or more factors can contribute.

Each nonconstant factor supplies a coefficient of size
\(O(B_\ell/q_\ell)=o(1)\). A product of two or more such coefficients
has modulus at most \(C(B_\ell/q_\ell)^2\). Whenever \(\lambda_{s,r}\ne1\),
we have \(1-\lambda_{s,r}\ge1\). Since \(\rho^{s-1}=1+o(1)\) uniformly
on \(I_\ell\), the number of available depths is at most
\[
 \sum_{s\in I_\ell}(1-\lambda_{s,r})
 \ll \sum_{s\in I_\ell}\rho^{s-1}(1-\lambda_{s,r})
 =(1-c)\sum_{s\in I_\ell}\rho^{s-1}\le (1-c)q_\ell.
\]
Multiplication gives the error in \eqref{eq:partial}. All
multipliers equal one at the prescribed residue.
\end{proof}

Classes with \(\tau=-1\) give conjugates.
Outside the classes only higher-order terms contribute,
for a total \(O(B_\ell^2/q_\ell)\). The increment vanishes for all
integer units \(|m|<M_\ell/10\).

\subsection{The later levels}
From level three on, a single depth suffices. The bound on
\(Q_\ell\) controls the fourth moment of the trigonometric
polynomial that prescribes the increments. We can therefore
clip its large values with little change to any Fourier
coefficient, filter out unwanted frequencies and restore the
prescribed coefficients. The resulting corrections have summable
supremum norms.

Fix \(\ell\ge3\) and abbreviate \(D=D_\ell\), \(M=M_\ell\)
and \(m_r=m_{\ell r}\). On the full cyclic group modulo
\(b^D\) with normalized counting measure, define
\[
 f(u)=-2\Re{\sum_{r<n_\ell}A_r\chi_D(-m_ru)},\qquad A_r=\rho^{1-D}B_{\ell r}.
\]
Since \(D=D_2+2d_*(\ell-2)\), we have \(\rho^{1-D}\ll n_\ell^{.01}\).
Hence \(\max|A_r|\ll n_\ell^{-.78}\) by \eqref{eq:tsize} and \eqref{eq:B}.
Bounding \(|2\Re{z}|\) by \(2|z|\) before expanding the fourth
power lets us use orthogonality and the count of additive relations.
We obtain
\(\|f\|_4^4\ll n_\ell^2\max|A_r|^4\ll n_\ell^{-1.12}\).
Modular relations are integer equalities since \(4\max|m_r|<b^D\).
Clipping to \([-n_\ell^{-.01},n_\ell^{-.01}]\) changes \(f\) in \(L^1\) by
at most \(n_\ell^{.03}\|f\|_4^4\ll n_\ell^{-1.09}\).

For integers \(0<i<j<b^D/2\), write
\[
 V_j(u)=\left|\sum_{k=0}^{j-1}\chi_D(ku)\right|^2,\qquad
 K_{i,j}=(V_j-V_i)/(j-i).
\]
Since \(\widehat V_j(q)=(j-|q|)_+\) on centered representatives,
\(\widehat K_{i,j}\) equals one for \(|q|\le i\) and vanishes for
\(|q|\ge j\). Also \(\|K_{i,j}\|_1\le(j+i)/(j-i)\).
To keep only the frequencies near the sites, we convolve the
clipped polynomial with
\[
 K_{\lceil3M/2\rceil,\lfloor2M\rfloor}
     -K_{\lceil M/10\rceil,\lfloor M/6\rfloor}.
\]
The kernel has \(L^1\) norm at most 20. Its multiplier vanishes
outside \(M/10<|q|<2M\) and equals one on \(M/6\le|q|\le3M/2\).
Subtracting the average over translates by multiples of \(b^{D-1}\)
then removes the frequencies divisible by \(b\). Both operations
fix \(f\) and are bounded on \(L^\infty\).
As each coefficient has changed by at most \(O(n_\ell^{-1.09})\),
we can restore the coefficients of \(\chi_D(-m_ru)\) and
\(\chi_D(m_ru)\) to \(-A_r\) and \(-\overline{A_r}\) by adding a
polynomial of norm \(O(n_\ell^{-.09})\). Every other coefficient
is \(O(n_\ell^{-1.09})\).

Let \(g_\ell\) be the restriction of the corrected polynomial to \(E\). It has norm \(O(n_\ell^{-.01})\) and mean
zero under \(\omega\) by \eqref{eq:unit-average}, since \(D\ge2\)
and every remaining frequency is prime to \(b\). For each fixed
grid, clipping is \(1\)-Lipschitz and all later operations are
linear in the clipped values and prescribed coefficients. Thus
\(g_\ell\) depends continuously on the displacements.

Distinct remaining frequencies are distinct modulo \(b^{D-1}\).
Thus on \(\mathcal C_{\ell r}^+\) the increment in \(Z\) is
\(B_{\ell r}\) at the prescribed residue modulo \(b^D\) and
\(-B_{\ell r}/4\) elsewhere. Outside the classes the increment is
\(O(n_\ell^{-1.09})\), and again vanishes for \(|m|<M/10\).

We have constructed the continuous probability density
\[
 \frac{d\eta}{d\omega}=1+\gamma\sum_{\ell=0}^2(\Pi_\ell-1)
                     +\sum_{\ell\ge3}g_\ell\ \ge\ 1/4 .
\]
Indeed the last sum converges uniformly with norm \(O(N^{-.01})\).
At each site the increments telescope through its ancestors and all
later increments vanish. Since \(p\sup|h_{\ell r}|=o(1)\), the
principal logarithm gives \eqref{eq:prescribe}. In particular
\(Z(m_{0r})\) is nonreal. Each \(h(m)\) for fixed integer unit \(m\)
depends continuously on only finitely many displacements.

\subsection{Other representatives}\label{sec:other}
Throughout this subsection \(m\) ranges over integers prime to \(b\).
The sum \(F_k\) includes every integer in a site's residue class.
A small weight \(m^{-2}\) can be offset by the factor
\(e^{-2\pi k\Im{h(m)}}\), so we must also bound the imaginary parts
at the other integers.

Outside all classes, summing the preceding errors gives
\(|h(m)|\ll1\), with \(h(m)=0\) for \(|m|<M_0/10\).
Every other integer unit has a deepest class, since membership
at level \(\ell\) requires \(|m|\ge M_\ell/10\). We call this
its \emph{last class} and by reflection take it to be
\(\mathcal C_{\ell r}^+\). Removing the site and summing on
\(m_{\ell r}+b^{H_\ell-1}\Z\) bounds the remaining weight
\(\sum m^{-2}\) by \(O(b^{-2H_\ell})\).

For \(\ell=0,1\), representatives with \(|m|\ge M_{\ell+1}/10\)
can still receive higher-order contributions from the products
at later levels \(i\le2\). We call these representatives
\emph{exceptional}. Their total weight is
\(O(b^{-H_\ell}/M_{\ell+1})\). With \(\epsilon_m=t_{\ell+1}/8\)
for these representatives and zero otherwise, we have
\begin{equation}\label{eq:other}
 |\Im{h(m)}|\le v_\ell+C/n_\ell+\epsilon_m,\qquad
 \begin{cases}
 U-C\le\Re{h(m)}\le C,&\ell\le2,\\
 |\Re{h(m)}-U-x_{\ell r}|\le C/n_\ell,&\ell\ge3 .
 \end{cases}
\end{equation}

The preceding levels give the exact parent value. Let
\(\Delta=h_{\ell r}-h_{\rm par}\). For \(\ell\le2\), the value
through level \(\ell\) is
\[
 h_{\rm par}+c\Delta+O\big((1-c)B_\ell^2/q_\ell\big)+O(N^{-190})
\]
by \eqref{eq:partial} and Taylor expansion, since \(p\le aN^{-200}\).
A failed congruence precludes a later match. At most one multiplier
is \(-1/4\), so \(c\ge-C/q_\ell\). In particular, at level zero
the possible real overshoot is \(O(|U|/q_0)=o(1)\).
At levels one and two \(\Re{\Delta}=O(1/n_\ell)\).

Set \(t_0=v_0\).
By \eqref{eq:tsize} and \eqref{eq:B},
\[
 \frac{B_\ell^2}{q_\ell}\ll
 \begin{cases}
 N^{-1.02}(\log N)^4,&\ell=0,\\
 N^{-.56}(\log N)^2,&\ell=1,\\
 N^{-1}(\log N)^2,&\ell=2
 \end{cases}
 \quad\text{and hence}\quad B_\ell^2/q_\ell=o(t_\ell).
\]
For \(0\le c\le1\), the absolute imaginary part of
\(h_{\rm par}+c\Delta\) is at most
\(v_\ell-(1-c)t_\ell+O(1/n_\ell)\).
The factor \(1-c\) in \eqref{eq:partial} lets this margin absorb the error even at
level two, where \(N^{-1}(\log N)^2/t_2\ll N^{-.6}\log N\).
For \(c<0\), the bound \(|c|\le1/4\) leaves a margin of at least \(3t_\ell/4\).

Only exceptional representatives can receive a contribution from
a later level \(i\le2\). They lie outside every class at that level.
Their additional error is \(O(\sum_{\ell<i\le2}B_i^2/q_i)
=o(t_{\ell+1})\), hence at most \(t_{\ell+1}/8\).

For \(\ell\ge3\) we first factor out \(e^{p h_{\rm par}}\).
Expanding the remaining logarithm gives the value through level
\(\ell\),
\[
 h_{\rm par}+p^{-1}\log(1+c(e^{p\Delta}-1))
 =h_{\rm par}+c\Delta+O(p|\Delta|^2),\qquad c\in\{1,-1/4\}.
\]
By \eqref{eq:tsize} the error is \(O(1/n_\ell)\).
For both the early and the later grids, the remaining levels
\(i>\ell\) with \(i\ge3\) contribute at most
\(O(\sum_{i>\ell}n_i^{-1.09})=O(1/n_\ell)\).
These estimates pass from \(Z\) to \(h\) with a bounded factor
because \(Z/C_\rho=1+o(1)\) uniformly. This proves \eqref{eq:other}.

\section{Estimates for the two Fourier equations}\label{sec:bands}

At \(z=0\) the sum in \eqref{eq:power}, multiplied by \(t^J\),
is periodic in \(\log t\). Section~\ref{sec:discrete} cancels its
nonzero integer Fourier modes. For \(z\ne0\) the weights depend
on the scale \(g\), so Section~\ref{sec:continuous} treats the
change by a Fourier transform on the line. Both arguments use
the same estimates. We keep each grid active in the range where
its weight dominates and turn it off where its weight is small.
On each frequency band the resulting errors must be summable
over all grids.

\subsection{Frequency bands}
To compare these ranges, we use a smooth even partition of unity
\(\psi_K\) on \(\R\), \(K=1,2,4,\ldots\), supported on
\(J_1=[-2,2]\) and \(J_K=\{K/2\le|\xi|\le2K\}\) for \(K>1\).
We choose \(\psi_1\) nonincreasing on the positive axis and
equal to one through \(1\), then set
\(\psi_K(\xi)=\psi_1(\xi/K)-\psi_1(2\xi/K)\) for \(K>1\).
With the Fourier conventions in Section~\ref{sec:bounds} the
two norms are
\begin{equation}\label{eq:bands}
 \|u\|_{\mathcal Y}=\sup_{K,y}|(\psi_K u)^\vee(y)|\quad(\Z),
 \qquad
 \|u\|_{\mathcal X}=\sup_{K,y}K^4\av y^2|(\psi_K u)^\vee(y)|
                   \quad(\R).
\end{equation}
The inverse transforms determine the displacements of the grid
points. On the line, \(\av y^2\) makes the samples summable
over \(g\), while \(K^4\) supplies the decay across grids needed
for the coefficient estimate in Section~\ref{sec:coeff}.

The spaces \(\mathcal Y\) and \(\mathcal X\) consist of complex
sequences on \(\Z\) and continuous complex functions on \(\R\),
respectively, of finite norm in \eqref{eq:bands}. The supremum
runs over \(y\in\R/\Z\) for sequences and \(y\in\R\) for functions.
Since
Fourier inversion gives \(\|\psi_Ku\|_\infty\le C K^{-4}\|u\|_{\mathcal X}\),
every Cauchy sequence converges uniformly. Passing to the limit in
the integral on each band proves completeness.

For a smooth function \(f\) on \(\R\), write
\([f]_K=\max_{0\le i\le4}\sup_{J_K}K^i|f^{(i)}|\).
In the sequence case we sample \(f\) on \(\Z\). In either setting
\begin{equation}\label{eq:kernel}
 |(\psi_K f)^\vee(y)|\le C[f]_K K(1+K|y|)^{-4},
\end{equation}
using distance to \(\Z\) for \(|y|\) in the sequence case.
For \(K|y|\le1\) the direct bound suffices. For \(K|y|>1\),
four integrations by parts give the decay on the line. In the
sequence case, four summations by parts give the same decay
because the fourth differences have absolute sum \(O(K^{-3}[f]_K)\).
The kernel thus has \(L^1\) norm at most \(C[f]_K\), even with
weight \(\av y^2\) on the line. Inserting the partition on the
input leaves only neighboring bands, so convolution bounds the
\(K\)-th band of \(fu\) by \(C[f]_K\|u\|\) in either space.

We also need a bound for \(n\) samples per unit length. If
\([f_{gr}]_K\le D\av g^{-2}\), \(g\in\Z\), \(0\le r<n\), then
\begin{equation}\label{eq:grid}
 \sup_y\av y^2
 \left|\left(\frac{\psi_K(\xi)}n\sum_{g,r}
   e^{-2\pi\ii(g-r/n)\xi}f_{gr}(\xi)\right)^\vee(y)\right|
          \le CD(1+K/n).
\end{equation}
For sequences, retain only the terms with \(g=0\) and omit
the weight \(\av y^2\).
As \(g,r\) vary, \(g-r/n\) ranges once over \(n^{-1}\Z\).
Using \(\av y^2\le C\av g^2(1+K|y-g+r/n|)^2\) in
\eqref{eq:kernel} reduces the estimate to a lattice sum. Its nearest
point contributes \(O(K/n)\), while an integral bounds the rest.
The same argument works on the circle. If several symbols occur
at one point, we add their bounds.

\subsection{The dominant levels}
For \(t\ge0\), \(\xi\in\R\) and \(\tau=\pm1\), put
\[
 \mathcal B(\xi)=\sum_{\ell,\tau}W_\ell e^{2\pi\tau v_\ell\xi},
 \qquad P_{\ell\tau}(\xi)=\frac{W_\ell e^{2\pi\tau v_\ell\xi}}{\mathcal B(\xi)},
 \qquad A_\ell(t)=P_{\ell,+}(t).
\]
All these sums converge locally uniformly with all derivatives.
By \eqref{eq:scales},
\begin{equation}\label{eq:adjacent}
 \frac{A_{\ell+1}(t)}{A_\ell(t)}=e^{L_\ell(t/k_\ell-1)} .
\end{equation}
Thus \(A_\ell(t)\) is maximal among the levels for
\(k_{\ell-1}\le t\le k_\ell\), with \(k_{-1}=0\). Choose even smooth cutoffs \(0\le\theta_\ell\le1\)
equal to one for \(3k_{\ell-1}/4\le|\xi|\le3k_\ell/2\), supported
in \(k_{\ell-1}/2\le|\xi|\le2k_\ell=n_\ell/32\), by rescaling
fixed cutoffs. Then \([\theta_\ell]_K\ll1\), and wherever
\(1-\theta_\ell\) or its derivatives are nonzero,
\(A_\ell(|\xi|)\le N^{-1900}\). Indeed, below the plateau the
preceding level dominates by at least \(e^{L_{\ell-1}/4}\)
when \(\ell>0\). Above it the next level dominates by at least
\(e^{L_\ell/2}\). Both bounds suffice since \(L_\ell\ge7900\log N\).

Set \(X_\ell=K/n_\ell\) and \(A_\ell^*=\sup_{\xi\in J_K}A_\ell(|\xi|)\).
For each fixed \(C_1\ge0\) and all sufficiently large \(N\),
\begin{align}
 \sup_K\sum_\ell e^{C_1 X_\ell}\sqrt{A_\ell^*}
     &\ll_{C_1}1,\label{eq:envsum}\\
 K^i|P_{\ell\tau}^{(i)}(\xi)|
     &\ll N^5(1+X_\ell)^4 A_\ell(|\xi|)
     \qquad(\xi\in J_K,\ 0\le i\le4). \label{eq:envder}
\end{align}
The two tails in \eqref{eq:envsum} follow from \eqref{eq:adjacent}.
For \(X_\ell\ge1/8\) we have
\(\sqrt{A_\ell^*}\le e^{-L_\ell(32X_\ell-1)/2}\le e^{-12L_\ell X_\ell}\),
whereas for \(X_\ell\le1/256\) the successive ratios of the
weights are at most \(N^{-3950}\). Since \(X_\ell\) halves at
each step, only a bounded number of levels lie between these
geometric tails. Increasing \(C_1\) absorbs any fixed power of
\(1+X_\ell\).

For \eqref{eq:envder}, fix \(\varepsilon=\operatorname{sgn}\xi\)
(either sign at zero). Dividing numerator and denominator by
\(e^{2\pi\varepsilon v_\infty\xi}\) leaves only exponentials
that are bounded by one on the chosen half-line. Write the
resulting quotient as \(P_{\ell\tau}=V/\mathcal B_*\).
When \(\tau=\varepsilon\), the scaled logarithmic slope of \(V\)
has magnitude
\(2\pi K(v_\infty-v_\ell)=K\sum_{i\ge\ell}L_i/k_i\ll N^{1.1}X_\ell\).
For the opposite sign the extra factor \(e^{-4\pi v_\ell|\xi|}\)
absorbs powers of \(Kv_\ell\) on \(J_K\) when \(K\ge2\), while
\(v_\ell\le N^{.04}\) suffices for \(K=1\). In either case,
\[
 \frac{K^i|V^{(i)}|}{\mathcal B_*}
 \ll N^{1.1i}(1+X_\ell)^i A_\ell(|\xi|),\qquad 0\le i\le4 .
\]
Summing over the signs and levels and applying \eqref{eq:envsum}
gives \(K^i|\mathcal B_*^{(i)}|/\mathcal B_*\ll N^{1.1i}\).
When we differentiate \(\mathcal B_*P_{\ell\tau}=V\) and divide
by \(\mathcal B_*\), each term with \(j\ge1\) derivatives on
\(\mathcal B_*\) is \(O(N^{1.1j})\) times the scaled derivative
of order \(i-j\) of \(P_{\ell\tau}\). Induction yields the same
bound as for the numerator. Since \(1.1i\le4.4<5\), this proves
\eqref{eq:envder}.

\subsection{Weights within a class}
From now on take \(R=N^{-20}\) and
\begin{equation}\label{eq:small}
 |\delta_{0r}|\le C R,\qquad |\delta_{\ell r}|\le C R/n_\ell
          \quad(\ell\ge1).
\end{equation}
Write \(\mathcal R_{\ell r}^\tau\) for the integers with last
class \(\mathcal C_{\ell r}^\tau\). For \(m\in\mathcal R_{\ell r}^\tau\) put
\[
 T_m(\xi)=\frac{n_\ell e^{-2\pi\ii(U+x_{\ell r})\xi}}{\mathcal B(\xi)}
                      \frac{e^{s_\xi h(m)}}{m^2},\qquad
 E_\ell(K)=e^{C_2 X_\ell}(A_\ell^*)^{1/2},
\]
with \(C_2\) a sufficiently large fixed constant.
At the site \(\tau m_{\ell r}\), \eqref{eq:sites} gives
\begin{equation}\label{eq:site-symbol}
 T_{\tau m_{\ell r}}=e^{\tau\ii a v_\ell}P_{\ell\tau}
     (1+e_{\ell r})e^{s_\xi\delta^\tau_{\ell r}},
 \qquad |e_{\ell r}|\le C N^{-300},
\end{equation}
where \(\delta^+=\delta\) and \(\delta^-=\overline{\delta}\).
The rounding error is independent of the frequency and the sign since
\[
 e_{\ell r}=\left(\frac{M_\ell b^{-x_{\ell r}}}{|m_{\ell r}|}\right)^2-1
          =O(N^{-300})
\]
by \eqref{eq:sites}.
Since \((1+K)|\delta_{\ell r}|\ll NR(1+X_\ell)\), the product
rule and \eqref{eq:envder} give \eqref{eq:site-bounds} at the
site. Estimate~\eqref{eq:other-bounds} concerns the remaining
integers in \(\mathcal R_{\ell r}^\tau\).
\begin{align}
 [T_{\tau m_{\ell r}}]_K&\ll N^5 E_\ell(K),\qquad
 [T_{\tau m_{\ell r}}-e^{\tau\ii a v_\ell}P_{\ell\tau}]_K
            \ll N^{-14}E_\ell(K), \label{eq:site-bounds}\\
 \sum_{\substack{m\in\mathcal R_{\ell r}^\tau\\m\ne\tau m_{\ell r}}}[T_m]_K
       &\ll N^{13}b^{-d_*}E_\ell(K) . \label{eq:other-bounds}
\end{align}

To prove \eqref{eq:other-bounds}, fix \(\xi\in J_K\) and set \(t=|\xi|\).
Choose \(\varepsilon=\operatorname{sgn}\xi\) (either sign at zero)
and hold it fixed when differentiating. Write
\[
 w_m=\frac{M_\ell^2b^{-2x_{\ell r}}}{m^2},\qquad
 x_m=\Re{h(m)}-U-x_{\ell r},\qquad
 y_m=-\varepsilon\Im{h(m)}-v_\ell .
\]
For this choice of sign we have the identity
\[
 T_m=w_m e^{\varepsilon\ii a v_\ell}P_{\ell\varepsilon}
                 e^{s_\xi(x_m-\varepsilon\ii y_m)} .
\]
By \eqref{eq:other}, \(x_m\ge-C\). We have \(K|x_m|\ll X_\ell\)
for \(\ell\ge3\) and \(K|x_m|\ll N^2X_\ell\) for \(\ell\le2\),
since then \(n_\ell\le4N\) and \(|U|\ll\log N\).
Also \(y_m\le C/n_\ell+\epsilon_m\), where
\(K\epsilon_m\ll L_\ell X_\ell\ll N^2X_\ell\).

Put \(u=2\pi t\max\{-y_m,0\}\). For \(K\ge2\) use \(K\le2t\),
and for \(K=1\) use \(|y_m|\ll N^{.04}\). In both cases
\[
 1+K(|x_m|+|y_m|)\ll N^2(1+X_\ell)(1+u).
\]
Writing \(\Delta_m=x_m-\varepsilon\ii y_m\), we have
\(K^i\partial_\xi^i e^{s_\xi\Delta_m}=(2\pi\ii K\Delta_m)^i e^{s_\xi\Delta_m}\)
and \(|e^{s_\xi\Delta_m}|\le C e^{CX_\ell+2\pi t\epsilon_m-u}\).
Since \((1+u)^4 e^{-u}\) is bounded, the product rule and
\eqref{eq:envder} yield, for \(0\le i\le4\),
\[
 K^i|T_m^{(i)}(\xi)|
 \ll w_m N^{13}(1+X_\ell)^8 e^{CX_\ell}
             A_\ell(t)e^{2\pi t\epsilon_m}.
\]
Here \(N^8\) comes from the exponential and \(N^5\) from the weight.

By Section~\ref{sec:other}, the representatives other than the site satisfy
\[
 \sum_{\rm ord} w_m\ll b^{-2d_*},\qquad
 \sum_{\rm exc} w_m\ll\frac{M_\ell^2}{b^{H_\ell}M_{\ell+1}}
                 =2^{-1/2}b^{-d_*}e^{-L_\ell/2}.
\]
For ordinary representatives \(\epsilon_m=0\). For exceptional ones
\(\epsilon_m=t_{\ell+1}/8\), so \eqref{eq:adjacent} gives
\[
 e^{-L_\ell/2}A_\ell(t)e^{2\pi t t_{\ell+1}/8}
   =e^{-3L_\ell/8}A_\ell(t)^{7/8}A_{\ell+1}(t)^{1/8}
   \le A_\ell(t)^{1/2}.
\]
Within each group the bound for \(K^i|T_m^{(i)}|/w_m\) is uniform
in \(m\). Take its supremum over the band, then sum the weights.
Absorbing \((1+X_\ell)^8e^{CX_\ell}\) into \(e^{C_2 X_\ell}\)
gives \eqref{eq:other-bounds}.

\section{Cancellation of the integer harmonics}\label{sec:discrete}

We now use the estimates of Section~\ref{sec:bands} to solve
\eqref{eq:target} at the peak centers. For the displacements
below, let \(\mathcal F(u)_k=e^{-2\pi\ii kU}F_k/\mathcal B(k)\).
We seek \(\mathcal F(u)=(R/4)\one_{\{k=0\}}\), so that all
nonzero harmonics vanish and \(\lambda=R\mathcal B(0)/4>0\).

Changing \(h\) at a site by \(\delta\) multiplies that site's
contribution by \(e^{s_k\delta}\). To make the linear term reproduce \(u_k\),
we divide by \(s_k\), cancel the phase in \eqref{eq:site-symbol}
and take the inverse Fourier sum on each grid.
For \(\|u\|_{\mathcal Y}\le R\) with
\(u_{-k}=\overline{u_k}\), set
\begin{equation}\label{eq:delta}
 \delta_{\ell r}=e^{-\ii a v_\ell}
       \sum_{k\in\Z}\frac{\theta_\ell(k)u_k}{s_k}
                         e^{-2\pi\ii k x_{\ell r}} .
\end{equation}
Conjugate symmetry and \(s_{-k}=\overline{s_k}\) make the sum real.
Both signs use this sum with prefactor \(e^{-\tau\ii a v_\ell}\).
Writing \(s(\xi)=s_\xi\), the multiplier \(\theta_\ell/s\)
has norm \(O(1/K)\) per band by
\eqref{eq:kernel}. At level zero sum \(1/K\) over all dyadic \(K\).
At later levels only \(K\asymp n_\ell\) occur.
This gives \eqref{eq:small} and permits the construction of
Section~\ref{sec:prescribe}.

We use the same cutoff here and in Section~\ref{sec:continuous}
to separate the extra copies produced by sampling. Choose a smooth
even function \(\chi^{\rm hi}\) that vanishes on \([-1/2,1/2]\)
and equals one for \(|\xi|\ge3/4\). Set
\[
 \chi_\ell^{\rm hi}(\xi)=\chi^{\rm hi}(\xi/n_\ell),\qquad
 [\chi_\ell^{\rm hi}]_K\ll1 .
\]
The derivative bound follows from \(K\asymp n_\ell\) on any band meeting the transition.

\begin{lemma}[Error on the integer frequencies]\label{lem:integer}
Let \(u_{-k}=\overline{u_k}\) and \(\|u\|_{\mathcal Y}\le R=N^{-20}\).
For the displacements \eqref{eq:delta}, the normalized sums
\(\mathcal F(u)\) have the same conjugate symmetry and satisfy
\begin{equation}\label{eq:discrete-error}
 \|\mathcal F(u)-u\|_{\mathcal Y}\ll N^{-100}+N^{10}R^2 .
\end{equation}
\end{lemma}
\begin{proof}
The terms at \(m\) and \(-m\) give conjugate symmetry.
We group the terms by last class. The contribution from
\(\mathcal R_{\ell r}^\tau\) is
\[
 \frac{e^{2\pi\ii kx_{\ell r}}}{n_\ell}
     \sum_{m\in\mathcal R_{\ell r}^\tau} T_m(k).
\]
We sum within each band before taking the supremum.
By \eqref{eq:grid}, \eqref{eq:envsum} and \eqref{eq:other-bounds},
the representatives other than the sites in these classes
contribute \(O(N^{13}b^{-d_*})\) in norm.

For the sites, first replace \((1+e_{\ell r})e^{s_k\delta^\tau_{\ell r}}\)
in \eqref{eq:site-symbol} by \(1+s_k\delta^\tau_{\ell r}\).
For \(|k|<3n_\ell/4\) the constant term averages to zero unless
\(k=0\). The linear term, including the prefactor in
\eqref{eq:site-symbol}, averages to
\[
                      P_{\ell\tau}(k)\theta_\ell(k)u_k .
\]
The phase in \eqref{eq:delta} cancels \(e^{\tau\ii a v_\ell}\).
The grid average selects indices \(j\equiv k\pmod{n_\ell}\).
Since \(|j|\le n_\ell/32\) and \(|k|<3n_\ell/4\), we have
\(|j-k|<n_\ell\). Thus \(j=k\), and the linear term vanishes
for \(n_\ell/32<|k|<3n_\ell/4\).
The resulting multiplier satisfies
\begin{equation}\label{eq:diagonal}
 \sup_K\left[1-\sum_{\ell,\tau}P_{\ell\tau}\theta_\ell\right]_K
       \ll N^{-100}.
\end{equation}
Since \(\sum_{\ell,\tau}P_{\ell\tau}=1\), the defect is the sum
of \(P_{\ell\tau}(1-\theta_\ell)\). On the support of each term
\(A_\ell\le N^{-1900}\), so \eqref{eq:envder} supplies a factor
\(N^{-950}\) while retaining \((A_\ell^*)^{1/2}\) for the summation
in \eqref{eq:envsum}.

The error after removing the zero mode of the constant term and
the diagonal linear term is the full grid average of these two
terms times \(\chi_\ell^{\rm hi}(k)\). For \(|k|\le n_\ell/2\)
the error and the cutoff both vanish. For
\(n_\ell/2<|k|<3n_\ell/4\) the full average and the terms removed
all vanish. For \(|k|\ge3n_\ell/4\) the cutoff is one and the
terms removed vanish. On the support of the cutoff,
\(A_\ell(|k|)\le N^{-1900}\). Since
\([1+s\delta^\tau_{\ell r}]_K\ll1+X_\ell\), the same split of
\(A_\ell\) and \eqref{eq:grid} give \(O(N^{-100})\) after summation.

For the Taylor and rounding errors, \eqref{eq:small} gives
\[
 \left[(1+e_{\ell r})e^{s\delta^\tau_{\ell r}}
                 -1-s\delta^\tau_{\ell r}\right]_K
       \ll (N^{-300}+N^2R^2)(1+X_\ell)^6 e^{CX_\ell}.
\]
After multiplication by the weight in \eqref{eq:envder},
the grid bound \eqref{eq:grid} and summation by \eqref{eq:envsum}
bound the error by \(O(N^5(N^{-300}+N^2R^2))\).

Outside all classes, \(|h(m)|\ll1\). For \(k\ne0\) the normalized
contribution is \(O(e^{-2\pi|k|(v_0-C)})\), whose absolute sum
is \(O(N^{-100})\). At zero the unnormalized contribution is
\(W_*+O(M_0^{-1})\), since all units with \(|m|<M_0/10\) are
unchanged. The constant terms from the sites give
\[
              2\sum_\ell W_\ell\cos(a v_\ell)
                     =-2W_0+O(W_1)=-W_*+O(W_1).
\]
Since \(\mathcal B(0)\asymp1\), the net cost at zero from these
constant terms is \(O(M_0^{-1}+W_1)\). Collecting the errors gives
\[
\begin{aligned}
 \|\mathcal F(u)-u\|_{\mathcal Y}
 &\ll \underbrace{N^{13}b^{-d_*}}_{\text{other representatives}}
      +\underbrace{N^{-100}(1+R)}_{\text{cutoffs}}
      +\underbrace{N^{-295}+N^7R^2}_{\text{rounding and Taylor error}}\\
 &\quad+\underbrace{e^{-2\pi(v_0-C)}}_{\text{outside, } k\ne0}
      +\underbrace{M_0^{-1}+W_1}_{k=0}.
\end{aligned}
\]
Here \(M_0=b^{d_*}\ge N^{2000}\), \(W_1=W_0 e^{-L_0}\)
and \(v_0\sim(\log N)^2\). This gives \eqref{eq:discrete-error},
whose right side is \(o(R)\).
\end{proof}

\subsection*{A single solution for all integer frequencies}
The first grid cancels the leading term at zero. To retain a
smaller positive constant, set
\[
 \mathcal H(u)=u-\mathcal F(u)+(R/4)\one_{\{k=0\}}.
\]
The error in Lemma~\ref{lem:integer} is \(o(R)\), so \(\mathcal H\)
maps the closed ball of conjugate-symmetric sequences into itself.
To see compactness for coordinatewise convergence, observe that
each frequency lies in at most three bands and the Fourier
coefficients of each band have modulus at most \(R\). Thus
\(|u_k|\le3R\). Each band condition involves finitely many
coordinates, so the ball is a closed subset of a countable
product of compact disks.

For fixed \(m\) only finitely many levels change \(h(m)\), since
\(M_\ell/10>|m|\) eventually. Each displacement in \eqref{eq:delta}
is a finite sum. The products at levels \(0,1,2\) are polynomials
in finitely many \(A_{\ell r}\) and their conjugates. At later
levels clipping and restoration are continuous by
Section~\ref{sec:prescribe}. The bounds in \eqref{eq:other} and
the bound outside all classes give \(|h(m)|\ll1+|U|+v_\infty\)
uniformly on the ball. For each fixed \(k\), dominated convergence
with majorant \(C_{N,J,k}m^{-2}\) now gives coordinatewise continuity
of \(\mathcal H\).

Let \(\Sigma_Q\) multiply coordinate \(k\) by \((1-|k|/Q)_+\) for
integers \(Q\ge1\). Convolution by the Fej\'er kernel contracts each band
\cite[Ch.~2, \S5.2]{SS}. Thus \(\Sigma_Q\mathcal H\) maps the compact
convex section supported in \(|k|<Q\) into itself. Brouwer's
theorem gives a fixed point \(u^{(Q)}\) in this section.
By compactness, a subsequence converges coordinatewise to
a single \(u^*\) as \(Q\to\infty\). For each fixed \(k\) the
multiplier tends to one. Passing to the limit in
\(u^{(Q)}_k=(1-|k|/Q)_+\mathcal H(u^{(Q)})_k\) therefore gives
\(u_k^*=\mathcal H(u^*)_k\) for every \(k\in\Z\).
The resulting measure \(\eta\) satisfies \eqref{eq:target}
with \(F_0=R\mathcal B(0)/4>0\), so \eqref{eq:mellin} gives
\eqref{eq:power} at \(z=0\). We keep this measure fixed.

\section{The weights across each interval}\label{sec:continuous}

We keep the measure \(\eta\) chosen in Section~\ref{sec:discrete}
and extend \eqref{eq:power} from \(z=0\) to a complex disk
\(|z|<r_*\). Since \(z=v/(2\pi)\) and \(d=W/\sigma\to0\),
this disk covers every \(|v|\le d\) for sufficiently large
\(\sigma\). For \(z\ne0\) the weights \(w_{gm}(z)\) depend on
\(g\), so shifting the scale no longer forces periodicity.
Subtracting the solution at \(z=0\) and multiplying by \(t^J\)
leaves an integrable function of \(\log t\). We vary the rates
\(Z_g(m,z)\) to make its Fourier transform vanish at every real
frequency.

\subsection{The transformed equation}
Set \(Z_g(m,z)=Z(m)e^{p d_g(m)}\). For \(|z|\le1/4\), expansion
of the two inverse squares gives
\[
 e_{gm}(z)=m^2w_{gm}(z)-1,\qquad
 |e_{gm}(z)|\le C\one_{\{g\ge0\}} |z|^2 b^{-2g}m^{-2}.
\]
Suppose \(|d_g(m)|\le1\) and \(\sum_g\sup_m|d_g(m)|<\infty\).
Define
\begin{equation}\label{eq:Q}
 \mathcal Q(z,d)(\xi)=
 \frac{e^{-2\pi\ii U\xi}}{s_\xi\mathcal B(\xi)}
 \sum_{g\in\Z} e^{-2\pi\ii g\xi}\sum_m'
 \frac{e^{s_\xi h(m)}}{m^2}\big[(1+e_{gm}(z))e^{s_\xi d_g(m)}-1\big].
\end{equation}
The sums converge locally uniformly in \(\xi\). We seek
\(\mathcal Q(z,d)=0\).

To derive this equation, set \(t=e^{py}/C_\rho\).
Subtract \(D(t)\) from the left side of \eqref{eq:power}
and multiply the difference by \(e^{ay}\).
In each term translate to \(x=y-g\), which cancels \(b^{-2g}\).
Integrating the derivative along the displacement segment bounds
the absolute term by
\[
 C m^{-2}(|e_{gm}(z)|+|d_g(m)|)\,
          e^{ax}(1+e^{px})e^{-c e^{px}} .
\]
Indeed, for \(H=h(m)+\theta d_g(m)\) with \(0\le\theta\le1\),
the estimate \eqref{eq:other}, the bound outside the classes
in Section~\ref{sec:other} and \(J\ge N^{200}\) imply
\(p|H|\ll p(1+|U|+v_\infty)=o(1)\) uniformly in \(g,m\).
Thus \(\Re{e^{pH}}\ge1/2\) and the principal logarithm of \(e^{pH}\)
is \(pH\). The \(L^1\) bounds are summable, so we can transform
term by term. With \(\lambda_\xi=(a-2\pi\ii\xi)/p\), substitution
of \(e^{px}\) and the gamma integral for rates in the right half-plane give
\[
 \int_\R e^{(a-2\pi\ii\xi)x}\exp(-e^{px}e^{pH})\,dx
  =\frac{\Gamma(\lambda_\xi)}p(e^{pH})^{-\lambda_\xi}
  =\frac{\Gamma(\lambda_\xi)}p e^{s_\xi H}.
\]
The transform of the difference with kernel \(e^{-2\pi\ii y\xi}\)
is therefore
\[
 \frac{\Gamma(\lambda_\xi)}p\,
             s_\xi\mathcal B(\xi)e^{2\pi\ii U\xi}\mathcal Q(z,d)(\xi).
\]
Hence \(\mathcal Q=0\) implies
\eqref{eq:power} for every \(t>0\) by Fourier uniqueness and
continuity.

\subsection{Sampling on the line}
To assign a single displacement to each unit at a given scale,
we pass from the nested classes in Section~\ref{sec:prescribe}
to smaller, disjoint classes. Let \(D_\ell^+=D_\ell+2\). The residue classes
\[
 \mathcal U_{\ell r}^\tau=\{y\in E:y\equiv\tau m_{\ell r}
                                \pmod{b^{D_\ell^+}}\}
\]
are pairwise disjoint. Each child of a level-\(\ell\) site
differs from its parent modulo \(b^{D_\ell+1}\), and all its
descendants preserve the new residue. Thus each integer in
\(\mathcal U_{\ell r}^\tau\) has last class
\(\mathcal C_{\ell r}^\tau\).

The factor \(s_\xi^{-1}\) in \eqref{eq:Q} already cancels the
derivative of \(e^{s_\xi d_g(m)}\) at zero. In place of the
Fourier sum in \eqref{eq:delta} we now sample the inverse transform
at \(g-x_{\ell r}\). As \(g,r\) vary, these points run once
through \(n_\ell^{-1}\Z\).

For \(u\in\mathcal X\) define \(d=\mathcal L u\) on \(E\) by
\begin{equation}\label{eq:L}
 d_g(m)=e^{-\tau\ii a v_\ell}(\theta_\ell u)^\vee(g-x_{\ell r})
                  \quad(m\in\mathcal U_{\ell r}^\tau),
 \qquad d_g(m)=0\quad\text{elsewhere}.
\end{equation}
The multiplier estimate after \eqref{eq:kernel} gives, on this class,
\begin{equation}\label{eq:Lbound}
 |d_g(m)|\ll\|u\|_{\mathcal X} h_\ell^*\av g^{-2},
 \quad h_0^*=1,\quad h_\ell^*=n_\ell^{-4}\quad(\ell\ge1).
\end{equation}
Here we have summed \(K^{-4}\) over the bands meeting
\(\theta_\ell\), which for \(\ell\ge1\) all have \(K\asymp n_\ell\).
In particular \(\|u\|_{\mathcal X}\le R\) implies both displacement
bounds preceding \eqref{eq:Q}.

Let \(\mathcal D u\) be \eqref{eq:Q} with the bracket replaced
by \(s_\xi d_g(m)\) for \(d=\mathcal L u\). This is the linear
part of the equation at \(z=0,\ u=0\).

\begin{lemma}[Linear estimate]\label{lem:linear}
For the measure \(\eta\) fixed in Section~\ref{sec:discrete} and
the sampling map \eqref{eq:L}, the operator \(\mathcal D\) satisfies
\begin{equation}\label{eq:linear}
        \|\mathcal D-I\|_{\mathcal X\to\mathcal X}\ll N^{-10}.
\end{equation}
\end{lemma}
\begin{proof}
First keep only the sites and use the leading symbol
\(e^{\tau\ii a v_\ell}P_{\ell\tau}\) in \eqref{eq:site-symbol}.
Its phase cancels the phase in \eqref{eq:L}. Writing
\(f=\theta_\ell u\), Poisson summation \cite[Ch.~5, \S3]{SS}
gives the contribution for a given level and sign
\begin{equation}\label{eq:sampling}
 \frac{P_{\ell\tau}(\xi)}{n_\ell}\sum_{g,r}
 e^{-2\pi\ii(g-x_{\ell r})\xi} f^\vee(g-x_{\ell r})
           =P_{\ell\tau}(\xi)\sum_{j\in\Z} f(\xi+jn_\ell).
\end{equation}
Set \(k=n_\ell g-r\). Each \(k\in\Z\) fixes \(r\) uniquely by
\(r\equiv-k\pmod{n_\ell}\), then \(g=(k+r)/n_\ell\).
In the negative exponential basis the periodization of \(f\) has
coefficient \(f^\vee(k/n_\ell)/n_\ell\) at index \(k\).
The series converges absolutely by \eqref{eq:Lbound}.
Both signs use the same grid positions.

The zero shifts in \eqref{eq:sampling} therefore sum to
\[
 u(\xi)\sum_{\ell,\tau} P_{\ell\tau}(\xi)\theta_\ell(\xi).
\]
Equation~\eqref{eq:diagonal} bounds the difference between the
multiplier of \(u(\xi)\) and one.
Since \(f\) vanishes outside
\([-n_\ell/32,n_\ell/32]\), the nonzero shifts vanish for
\(|\xi|\le n_\ell/2\), all shifts vanish in the transition, and
the zero shift vanishes for \(|\xi|\ge3n_\ell/4\). Thus the sum
of the nonzero shifts, including the factor \(P_{\ell\tau}\), equals
the left side of \eqref{eq:sampling} times \(\chi_\ell^{\rm hi}(\xi)\)
from Section~\ref{sec:discrete}. On its support \(A_\ell\le N^{-1900}\).
As in \eqref{eq:diagonal}, \eqref{eq:envder} retains a factor
\((A_\ell^*)^{1/2}\) after gaining \(N^{-950}\).
To estimate the weighted band norm in \eqref{eq:grid}, we combine \eqref{eq:Lbound} with
\begin{equation}\label{eq:hstar}
                 K^4h_\ell^*\le N^4(1+X_\ell)^4 .
\end{equation}
Summing by \eqref{eq:envsum} bounds the shifted terms by \(O(N^{-100})\) in operator norm.

For the true symbols, \eqref{eq:site-bounds}, \eqref{eq:other-bounds}
and \eqref{eq:grid} bound the additional error on band \(K\) by
\[
 C\|u\|_{\mathcal X}\sum_\ell K^4h_\ell^*(1+X_\ell)
              (N^{-14}+N^{13}b^{-d_*})E_\ell(K).
\]
This proves \eqref{eq:linear} by \eqref{eq:hstar} and \eqref{eq:envsum}.
Here and below we sum within each band before taking the supremum.
Local uniform convergence in \(\xi\) justifies the band integrals.
\end{proof}

\subsection{The nonlinear correction}
Write \(\|\cdot\|=\|\cdot\|_{\mathcal X}\) and
\(\mathcal E(z,u)=\mathcal Q(z,\mathcal L u)-\mathcal D u\).

\begin{lemma}[Nonlinear remainder]\label{lem:nonlinear}
For \(|z|\le1/4\) and \(u,v\in\mathcal X\) with
\(\|u\|,\|v\|\le R=N^{-20}\), we have
\begin{align}
 \|\mathcal E(z,0)\|&\ll N^{10}|z|^2,\label{eq:error0}\\
 \|\mathcal E(z,u)-\mathcal E(z,v)\|
    &\ll N^{10}(2R+|z|^2)\|u-v\|. \label{eq:lipschitz}
\end{align}
\end{lemma}
\begin{proof}
For \(u=0\) the factor in \eqref{eq:Q} after division by \(s_\xi\)
is \(e_{gm}/s_\xi\). In a last class, \(|m|\gg M_\ell\) gives
\[
 [e_{gm}/s]_K\ll |e_{gm}|\ll
     |z|^2\one_{\{g\ge0\}} b^{-2g} M_\ell^{-2}.
\]
The sum of the symbol bounds at one grid point is
\(O(N^5 E_\ell(K))\) by \eqref{eq:site-bounds} and \eqref{eq:other-bounds}.
Since \(K^4 M_\ell^{-2}\le (1+X_\ell)^4\) by the growth of \(M_\ell\),
\eqref{eq:grid} and \eqref{eq:envsum} bound this part by \(O(N^5|z|^2)\).

Outside all classes \(d_g=0\) and \(|h(m)|\ll1\).
Here \(\mathcal B(\xi)\ge W_0 e^{2\pi v_0|\xi|}\) and
\(|\mathcal B^{(i)}|/\mathcal B\le(2\pi v_\infty)^i\).
Four scaled derivatives introduce a factor of at most
\(C(1+K)^4(1+|U|+v_\infty+g)^4\) against \(b^{-2g}m^{-4}\)
for \(g\ge0\). Thus the seminorm of the summed contribution is
\(O(N|z|^2)\) at \(K=1\) and \(O(N|z|^2(1+K)^4e^{-cKv_0})\)
otherwise. By \eqref{eq:kernel}, passing to the weighted band
norm introduces a factor of at most \(CK^5\). This proves \eqref{eq:error0}.

For \eqref{eq:lipschitz}, let \(d,d'\) now denote the individual
samples of \(\mathcal L u,\mathcal L v\), and \(d_t=d'+t(d-d')\).
After division by \(s_\xi\), the difference of the nonlinear
factors is
\[
 E_{gm}(\xi)=(d-d')\int_0^1\big[(e^{s_\xi d_t}-1)+e_{gm}(z)e^{s_\xi d_t}\big]\,dt .
\]
It vanishes off the classes in \eqref{eq:L}. On a class,
\eqref{eq:Lbound} gives \((1+K)|d_t|\ll NR(1+X_\ell)\).
For \(\xi\in J_K\) and \(|w-\xi|\le K/64\), we have
\(|s_w|\ll K\), so \(|s_wd_t|\le1+X_\ell\) for large \(N\).
Since \(|e^v-1|\le |v|e^{|v|}\) and \(|e_{gm}(z)|\ll |z|^2\),
the sample bound \eqref{eq:Lbound} for \(d-d'\) yields
\[
 \sup_{|w-\xi|\le K/64}|E_{gm}(w)|
 \ll \frac{\|u-v\|h_\ell^*}{\av g^2}
 N(2R+|z|^2)(1+X_\ell)e^{X_\ell}.
\]
Since \(E_{gm}\) is entire, Cauchy's estimate introduces at most
\(i!(64/K)^i\) for the \(i\)-th derivative. The factor \(K^i\)
in \([E_{gm}]_K\) cancels this dependence on \(K\). The class
bound supplies \(CN^5 E_\ell(K)\), and \eqref{eq:grid} contributes
\(C(1+X_\ell)\). Combining these factors with
\(K^4 h_\ell^*\le N^4(1+X_\ell)^4\) from \eqref{eq:hstar}
and summing by \eqref{eq:envsum} proves \eqref{eq:lipschitz}.
\end{proof}

\subsection*{Solving the equation}
For \(|z|<N^{-16}\), iterate
\[
 u\longmapsto u-\mathcal Q(z,\mathcal L u)
            =(I-\mathcal D)u-\mathcal E(z,u)
\]
from zero. By Lemmas~\ref{lem:linear} and~\ref{lem:nonlinear},
the Lipschitz constant on the ball is at most
\(C[N^{-10}+N^{10}(2R+|z|^2)]<1/2\) for large \(N\).
The map moves zero by at most \(CN^{10}|z|^2\le CN^{-22}<R/2\).
It therefore maps the ball into itself.
The iterates converge uniformly on this disk to the unique
solution in the ball, with \(\|u(z)\|\ll N^{10}|z|^2\).

We prove by induction that each iterate is jointly continuous in
\((z,\xi)\) and analytic in \(z\) at fixed \(\xi\). The zero
iterate has both properties. Given them for the current iterate,
the integrand in \eqref{eq:L} is jointly measurable, with compact
frequency support and an integrable majorant from the ball bound.
Dominated convergence gives continuity of each sample. Integrating
around a triangle in \(z\) and applying Fubini's theorem gives zero,
so the samples are analytic by Morera's theorem. On compact frequency
intervals \(I\), \eqref{eq:Lbound} bounds the summands of
\eqref{eq:Q} by \(C_{N,J,I}m^{-2}\av g^{-2}\). Local uniform
convergence therefore gives both properties for the next iterate.
Since evaluation and sampling are continuous on \(\mathcal X\),
the uniform limit and its samples remain analytic in \(z\).

Uniqueness makes the solution even in \(z\). For real \(z\),
pairing \(m\) with \(-m\) preserves
\(u(-\xi)=\overline{u(\xi)}\) at each iteration and hence
\(d_g(-m,z)=\overline{d_g(m,z)}\) in the limit.
By \eqref{eq:Lbound} the samples tend to zero uniformly as
\(z\to0\). Since \(Z\) is bounded and
\(\Re{Z(m)}\ge1-\cos(2\pi/b)\), on a common smaller disk
\(\Re{Z_g}\ge(1-\cos(2\pi/b))/2>1/4\).
This completes the proof of \eqref{eq:power}.

\section{Fourier coefficients of the correction}\label{sec:coeff}

To complete Lemma~\ref{lem:power}, we must realize the changes
of rate from Section~\ref{sec:continuous} by a single signed
measure \(\beta_z\) on \(H\) for each real \(z\). Only the scales
\(g\ge0\) correspond to integer frequencies \(q=b^gm\).
At these frequencies we need the values
\(\rho^g[Z_g(m,z)-Z(m)]\) in \eqref{eq:beta}, with the coefficient
bound \eqref{eq:conductor} that protects small residue masses.
We extend these values to \(\Z_b\) by setting, for \(z\) in
the common complex disk,
\[
 B_z(0)=0,\qquad B_z(b^g m)=\rho^g Z(m)(e^{p d_g(m,z)}-1)
              \quad(g\ge0,\ m\in E).
\]
With the characters of Appendix~\ref{sec:adic}, set
\(\beta_z(u)=\widehat B_z(u)=
\int_{\Z_5} B_z(q)\overline{\gamma_u(q)}\,dq\).
By \eqref{eq:adic-class}, the indicator of a class modulo \(b^S\)
has coefficients of modulus \(b^{-S}\) at conductors at most \(S\)
and zero elsewhere. Their absolute sum is one.
In \eqref{eq:Z} only depth \(\cond\)
contributes at conductor \(\cond\ge1\), since \(\eta\) charges units.
Each residue there has mass \(O_{N,J}(b^{-\cond})\), so the coefficient
is \(O_{N,J}((\rho/b)^\cond)\). Both expansions converge absolutely.

For \(\mathcal U=\mathcal U_{\ell r_0}^{\tau}\) from \eqref{eq:L},
the coefficient of \(\one_{\mathcal U} Z\) at conductor \(\cond\)
is bounded by
\[
 C_{N,J}
 \begin{cases}
 b^{-D_\ell^+},&\cond\le D_\ell^+,\\
 (\rho/b)^\cond,&\cond>D_\ell^+.
 \end{cases}
\]
For \(\cond\le D_\ell^+\), the bound follows from boundedness
of \(Z\) and the Haar mass \(b^{-D_\ell^+}\) of the class.
For \(\cond(u)>D_\ell^+\), every nonzero coefficient of
\(\one_{\mathcal U}\) has index \(v\) with \(\cond(v)\le D_\ell^+\),
so \(\cond(u-v)=\cond(u)\). The convolution therefore uses only
coefficients of \(Z\) at conductor \(\cond(u)\), with weights
of absolute sum one.
Rescaling a class by \(b^g\) gives the factor \(b^{-g}\) and
replaces \(\cond\) by \((\cond-g)_+\) by \eqref{eq:adic-lift}.

Write \(d_{g,\mathcal U}(z)\) for the common value of \(d_g\)
on \(\mathcal U\) and let \((f)_g\) be the rescaling in
\eqref{eq:adic-lift}. The classes \(b^g\mathcal U\) are disjoint,
so at most one term is nonzero at each point in the expansion
\[
 B_z=\sum_{g\ge0}\sum_{\ell,r_0,\tau}
       \rho^g\big(e^{p d_{g,\mathcal U}(z)}-1\big)
              (\one_{\mathcal U} Z)_g,
 \qquad \mathcal U=\mathcal U_{\ell r_0}^\tau .
\]
By \eqref{eq:Lbound} and the fixed point bound
\(\|u(z)\|_{\mathcal X}\ll N^{10}|z|^2\) in Section~\ref{sec:continuous},
we have \(|d_{g,\mathcal U}(z)|\ll N^{10}|z|^2 h_\ell^*\av g^{-2}\).
For \(|d|\le1\) and \(p\le1/2\),
\(|e^{pd}-1|\le p|d|e^{p|d|}\le2p|d|\). Hence the scalar multiplying
each rescaled function is \(O_{N,J}(\rho^g |z|^2 h_\ell^*\av g^{-2})\).
If \(\cond\le g+D_\ell^+\), the rescaled bound follows from
\(\rho^g b^{-g-D_\ell^+}\le(\rho/b)^\cond\rho^{-D_\ell^+}\).
If \(\cond>g+D_\ell^+\), it follows from
\(\rho^g b^{-g}(\rho/b)^{\cond-g}=(\rho/b)^\cond\).
The estimates sum over all sites, both signs and all \(g\ge0\) since
\[
 \sum_\ell n_\ell h_\ell^*\rho^{-D_\ell^+}<\infty,
 \qquad \sum_{g\ge0}\av g^{-2}<\infty .
\]
To see the first convergence, recall that \(q_\ell=1\) for
\(\ell\ge3\). Hence \(D_\ell^+=D_2^++2d_*(\ell-2)\). Since
\(p=2\log b/J\), \(d_*=\lceil2000\log_b N\rceil\) and
\(J\ge N^{200}\), we have \(2pd_*\le .01\log2\) for large \(N\).
It follows that
\[
 n_\ell h_\ell^*\rho^{-D_\ell^+}
 =n_\ell^{-3}e^{pD_\ell^+}\ll_{N,J}n_\ell^{-2.99}
 \qquad(\ell\ge3).
\]

\begin{proof}[Completion of the proof of Lemma~\ref{lem:power}]
The coefficients \(\beta_z(u)\) satisfy \eqref{eq:conductor}
and are even and analytic in \(z\) by local uniform convergence.
Since \(\sum_u P(u)<\infty\), the series over classes, scales
and characters converges absolutely. We may therefore sum each
class expansion first, recovering \(B_z\) pointwise and hence
\eqref{eq:beta} at every integer. All classes vanish at zero,
so \(\sum_u\beta_z(u)=0\). For real \(z\) the identity
\(B_z(-q)=\overline{B_z(q)}\) makes the coefficients real.
\end{proof}

The same factor \(P(u)\) now appears in the bound on
\(\beta_z(u)\) in \eqref{eq:conductor} and in the lower bound on
\(\nu(u)\) in \eqref{eq:poisson}. Thus the comparison in
Section~\ref{sec:residue} is uniform even for residues of arbitrarily
small mass. It gives Lemma~\ref{lem:returns}, the last estimate
in the proof of Theorem~\ref{thm:law}. In particular the probabilities
in \eqref{eq:mass} are positive and give \eqref{eq:question} at
every positive integer time.

\appendix
\section{Residues and Fourier analysis on the 5-adic integers}\label{sec:adic}

The jumps in Section~\ref{sec:residue} use independent draws
from a single law whose reductions modulo successive powers of
five must agree. For example, the residue \(17\) modulo \(25\)
forces the residue \(2\) modulo \(5\). A \(5\)-adic integer \(y\) records a whole
sequence \(y_s\in\{0,\ldots,5^s-1\}\) with
\(y_{s+1}\equiv y_s\pmod{5^s}\). Addition and multiplication are
performed at each depth. Write \([y]_{5^s}=y_s\).
For this description of \(\Z_5\) and its Fourier analysis see
Gouv\^ea \cite{Gou}, Brillinger \cite[\S\S2.1--2.2]{Bril} and
Taibleson \cite[Ch.~II, \S6]{Tai}.

\subsection*{The two uniform measures}
We normalize additive Haar measure \(dq\) on \(\Z_5\) to have
mass one \cite[\S2.2]{Bril}. Translation invariance assigns mass
\(5^{-s}\) to each residue class at depth \(s\). Conditioning on a
nonzero first residue gives the uniform law \(\omega\) on the units
\(E=\Z_5^\times\), with equal mass on the \(4\cdot5^{s-1}\) unit
classes at depth \(s\). For \(\chi_s(y)=e^{2\pi\ii [y]_{5^s}/5^s}\),
the character average is the Ramanujan sum \(c_{5^s}([y]_{5^s})\)
divided by \(4\cdot5^{s-1}\) \cite[Eqs.~(2.5) and~(2.7)]{Ram}.
Thus for \(s\ge1\),
\begin{equation}\label{eq:unit-average}
 \int_E\chi_s(yu)\,d\omega(u)
  =\frac{5\one_{5^s\mid y}-\one_{5^{s-1}\mid y}}4.
\end{equation}
To see this directly, subtract the sum over multiples of five,
\(5^{s-1}\one_{5^{s-1}\mid y}\), from the sum over all residues,
\(5^s\one_{5^s\mid y}\), and divide by \(4\cdot5^{s-1}\).

For example, the fraction \(7/25\) in Figure~\ref{fig:returns}
corresponds to \(s=2\) and \(f=7\) in \eqref{eq:character}.
Applying \eqref{eq:unit-average} to \(y-7\) gives multiplier
\(1\) on \(7\bmod25\), \(-1/4\) on \(2,12,17,22\bmod25\),
and zero outside \(2\bmod5\). The five multipliers sum to zero.

\subsection*{The choice of base}
The phase alignment of Figure~\ref{fig:returns} works in any
integer base \(b\ge2\), since \(b^g(m/b^r)\in\Z\) for \(m\in\Z\)
and integers \(g\ge r\ge0\). Two steps require \(b\ge3\).
Consider two jump numerators, both nonzero modulo \(b\).
For their sum to be \(a\bmod b\), the first numerator must
avoid \(0\) and \(a\) modulo \(b\). This leaves \(b-1\)
choices if \(a=0\) and \(b-2\) otherwise
(Section~\ref{sec:residue}). In base two the sum is always even.
Section~\ref{sec:harmonics} also needs three distinct next
digits, one for the parent and one for each child.

Two estimates select five. For a prime \(b\), the subtraction
in \eqref{eq:unit-average} gives \(-1/(b-1)\) when only the
last digit differs. Its magnitude is one in base two and
\(1/2\) in base three. To retain three quarters of the imaginary
displacement in Section~\ref{sec:prescribe}, we require
\(1/(b-1)\le1/4\), hence \(b\ge5\).
As \(b\) increases, the nearest nontrivial \(b\)-th root of
unity approaches \(1\). For \(y\in E\) the first term of
\eqref{eq:Z} gives \(\Re{Z(y)}\ge1-\cos(2\pi/b)\).
Section~\ref{sec:continuous} requires half this bound to
exceed \(1/4\), hence \(b<6\).

Grouping digits preserves the fractions. For example,
\(\Z[1/8]=\Z[1/2]\) and \(\Z[1/9]=\Z[1/3]\).
A block of three binary digits admits the even numerator
\(2\) because \(8\nmid2\). A
\href{https://github.com/JALB-epsilon/bms-gaussian-counterexample/blob/manuscript-2026-12-13-r5/transparency/Other_bases.md}{companion note}
adapts the rate bound and frequency cutoffs to other primes.
The Lean construction uses five.

\subsection*{Characters and depth}
Taibleson \cite[Ch.~II, \S6]{Tai} develops Fourier analysis on
the ring of integers of a local field. For \(\Z_5\), the additive
characters are indexed by \(H=\Z[1/5]/\Z\), as Enstad, Jakobsen
and Luef recall in \cite[pp.~189--190]{EJL}. For
\(u=j/5^s\bmod1\) put \(\gamma_u(q)=\chi_s(jq)\) and
\(\gamma_0=1\). Compatibility makes this independent of the
representation. The least such \(s\) is the conductor exponent
\(\cond(u)\), with \(\cond(0)=0\). The subgroups \(5^s\Z_5\)
form a neighborhood base at zero. Every continuous character
maps one of them into a small arc around \(1\) containing no
nontrivial subgroup. Its restriction to that subgroup is therefore
trivial, so it factors through the residues modulo \(5^s\).

For \(f\in L^1(\Z_5)\) set
\(\widehat f(u)=\int_{\Z_5}f(q)\overline{\gamma_u(q)}\,dq\).
For a class \(C=r+5^S\Z_5\), finite Fourier inversion gives
\begin{equation}\label{eq:adic-class}
 \one_C(q)=5^{-S}\sum_{\cond(u)\le S}
              \overline{\gamma_u(r)}\,\gamma_u(q).
\end{equation}
The coefficients have absolute sum one. If \(\cond(u)>S\),
then \(\cond(u-v)=\cond(u)\) for every \(\cond(v)\le S\).
Thus multiplication by \(\one_C\) averages coefficients at the
same conductor, with phases.

Finally, set \(f_g(q)=f(q/5^g)\) on \(5^g\Z_5\) and zero elsewhere.
Substitution gives
\begin{equation}\label{eq:adic-lift}
 \widehat{f_g}(u)=5^{-g}\widehat f(5^g u),\qquad
 \cond(5^g u)=\max\{\cond(u)-g,0\}.
\end{equation}
These two formulas account for the powers of \(5\) in
Section~\ref{sec:coeff}.

\section*{Formal verification and reproducibility}\label{sec:verification}
The \href{https://github.com/JALB-epsilon/bms-gaussian-counterexample/tree/main/paper}{\LaTeX{} sources} are in
\href{https://github.com/JALB-epsilon/bms-gaussian-counterexample/tree/manuscript-2026-12-13-r5}{\texttt{JALB-epsilon/bms-gaussian-counterexample}}.
The \href{https://github.com/JALB-epsilon/bms-gaussian-counterexample/tree/manuscript-2026-12-13-r5/lean}{Lean proof} and
\href{https://github.com/JALB-epsilon/bms-gaussian-counterexample/tree/manuscript-2026-12-13-r5/transparency}{research record} are archived at tag
\href{https://github.com/JALB-epsilon/bms-gaussian-counterexample/tree/manuscript-2026-12-13-r5}{\texttt{manuscript-2026-12-13-r5}}.
In Lean, \href{https://github.com/JALB-epsilon/bms-gaussian-counterexample/blob/manuscript-2026-12-13-r5/lean/Counterexample.lean}{\texttt{theorem1}} proves Theorem~\ref{thm:law} using
\href{https://github.com/JALB-epsilon/bms-gaussian-counterexample/blob/manuscript-2026-12-13-r5/lean/CircleEvidence.lean}{\texttt{harmonic\_construction}} for the returns.
\href{https://github.com/JALB-epsilon/bms-gaussian-counterexample/blob/manuscript-2026-12-13-r5/lean/PlainStatement.lean}{\texttt{corollary1}} proves Corollary~\ref{cor:sqrt} and
\href{https://github.com/JALB-epsilon/bms-gaussian-counterexample/blob/manuscript-2026-12-13-r5/lean/PlainStatement.lean}{\texttt{corollary2}} proves Corollary~\ref{cor:sharp}.
The proof
\href{https://github.com/JALB-epsilon/bms-gaussian-counterexample/blob/manuscript-2026-12-13-r5/lean/CompareWalk.lean}{\texttt{check\_theorem1\_iff}} identifies the \href{https://github.com/JALB-epsilon/bms-gaussian-counterexample/blob/manuscript-2026-12-13-r5/lean/Theorem1.lean}{compact} and
\href{https://github.com/JALB-epsilon/bms-gaussian-counterexample/blob/manuscript-2026-12-13-r5/lean/MathlibWalkStatement.lean}{expanded statements} with the same law and scale.

In the \href{https://github.com/JALB-epsilon/bms-gaussian-counterexample/blob/manuscript-2026-12-13-r5/transparency/formal/DirectAnswer.lean}{original formulation},
Lean gives one infinite iid sequence with an asymmetric,
non-Gaussian law. Its partial sums are integrable and satisfy
\(\E|S_n|=\sqrt n\) for every \(n\ge1\).

The \href{https://github.com/JALB-epsilon/bms-gaussian-counterexample/blob/manuscript-2026-12-13-r5/lean/docs/ProofMap.md}{proof map}
matches Sections~\ref{sec:law}--\ref{sec:coeff} to Lean. An \href{https://github.com/JALB-epsilon/bms-gaussian-counterexample/blob/manuscript-2026-12-13-r5/transparency/formal/NumberedLemmas.lean}{index of all eight lemmas}
lists their declarations. A
\href{https://github.com/JALB-epsilon/bms-gaussian-counterexample/blob/manuscript-2026-12-13-r5/lean/docs/TraceTheorem.lean}{dependency check}
traces the proof.
The \href{https://github.com/JALB-epsilon/bms-gaussian-counterexample/blob/manuscript-2026-12-13-r5/lean/CHECKS.md}{verification guide}
gives the replay commands for Lean~4.29.0-rc3 and mathlib \texttt{e8ea1af}.
The \href{https://github.com/JALB-epsilon/bms-gaussian-counterexample/blob/manuscript-2026-12-13-r5/lean/verification/statements.txt}{axiom reports}
list only \texttt{propext}, \texttt{Classical.choice} and \texttt{Quot.sound}.
\href{https://github.com/JALB-epsilon/bms-gaussian-counterexample/tree/manuscript-2026-12-13-r5/transparency/formal}{Supplementary proofs}
cover the full range of finite moments and mutual singularity.
The \href{https://github.com/JALB-epsilon/bms-gaussian-counterexample/blob/manuscript-2026-12-13-r5/transparency/formal/checked.txt}{joint replay}
checks the uniform expansion in Lemma~\ref{lem:central},
the estimate for all \(5\)-adic units in Lemma~\ref{lem:partial}
and the common choice of sites in Lemmas~\ref{lem:integer},
\ref{lem:linear} and~\ref{lem:nonlinear}.
Lean also checks the
\href{https://github.com/JALB-epsilon/bms-gaussian-counterexample/blob/manuscript-2026-12-13-r5/transparency/formal/BaseFive.lean}{digit calculations}
and the \href{https://github.com/JALB-epsilon/bms-gaussian-counterexample/blob/manuscript-2026-12-13-r5/transparency/formal/ZetaWeight.lean}{inverse-square sum}
for general bases.

\section*{Acknowledgments}
I thank Professor Philip Ernst for posing the problem in the
\(\sqrt n\) form of Corollary~\ref{cor:sqrt}. I am also grateful to
Lawrence Berkeley National Laboratory for its research environment.

\begin{samepage}
\section*{Statement on AI use}
I initiated and led the research, developing the proof with
OpenAI's Astra (GPT-6.2 and GPT-6.3) and Anthropic's Claude
Fable~5 and~5.2. Astra and Fable contributed substantially to the
ideas, estimates and proof checks. Fable also helped review the
literature. I used Claude Opus (including~5.5), Gemini~4 Carbon
and Gemini Neon. Teams of Astra, Opus and Neon agents tested
alternatives and checked the proof. Gemini suggested revisions.
OpenAI Codex (GPT-6) assisted with the literature search, drafted
and revised the paper, and developed the Lean formalization.
The \href{https://github.com/JALB-epsilon/bms-gaussian-counterexample/blob/manuscript-2026-12-13-r5/transparency/Development.md}{research record}
documents this work. I take responsibility for the results
and their presentation.
\end{samepage}



\begin{thebibliography}{15}

\bibitem{Br}
M. Braverman,
\href{https://doi.org/10.1007/BF02213367}{A characterization of probability
distributions by moments of sums of independent random variables},
\emph{J. Theoret. Probab.} \textbf{7} (1994), 187--198.

\bibitem{BMS}
M. Braverman, C. Mallows and L. Shepp,
\href{https://doi.org/10.1137/1140027}{Characterization of a probability law
by absolute moments of its partial sums},
\emph{Theory Probab. Appl.} \textbf{40} (1996), 238--249.
Russian original, \href{https://www.mathnet.ru/eng/tvp3476}{\emph{Teor. Veroyatnost. i Primenen.}
\textbf{40} (1995), 270--285}.

\bibitem{Bril}
D. R. Brillinger,
\href{https://www.stat.berkeley.edu/~brill/Papers/padic.pdf}{Some asymptotics of
finite Fourier transforms of a stationary \(p\)-adic process},
\emph{J. Combin. Inform. System Sci.} \textbf{16} (1991), 155--169.

\bibitem{EJL}
U. B. R. Enstad, M. S. Jakobsen and F. Luef,
\href{https://doi.org/10.1016/j.crma.2018.12.004}{Time-frequency analysis
on the adeles over the rationals},
\emph{C. R. Math. Acad. Sci. Paris} \textbf{357} (2019), 188--199.

\bibitem{EJ}
C.-G. Esseen and S. Janson,
\href{https://doi.org/10.1016/0304-4149(85)90048-1}{On moment conditions
for normed sums of independent variables and martingale differences},
\emph{Stochastic Process. Appl.} \textbf{19} (1985), 173--182.

\bibitem{FGD}
P. Flajolet, X. Gourdon and P. Dumas,
\href{https://doi.org/10.1016/0304-3975(95)00002-E}{Mellin transforms
and asymptotics: Harmonic sums},
\emph{Theoret. Comput. Sci.} \textbf{144} (1995), 3--58.

\bibitem{Gou}
F. Q. Gouv\^ea,
\href{https://doi.org/10.1007/978-3-030-47295-5}{\emph{\(p\)-adic
Numbers: An Introduction}}, 3rd ed., Springer, Cham, 2020.

\bibitem{IC}
A. I. Il'inskii and G. P. Chistyakov,
\href{https://doi.org/10.1137/S0040585X97976246}{On the problem of characterizing
probability distributions by absolute moments of partial sums},
\emph{Theory Probab. Appl.} \textbf{42} (1998), 426--432.
Russian original, \href{https://www.mathnet.ru/eng/tvp1945}{\emph{Teor. Veroyatnost. i Primenen.}
\textbf{42} (1997), 473--481}.

\bibitem{Neu}
M. V. Neupokoeva,
On recovering a distribution by the moments of sums of independent
random variables, in \emph{Stability Problems for Stochastic Models},
VNIISI, Moscow, 1989 (in Russian).

\bibitem{PU}
M. Peligrad and S. Utev,
\href{https://doi.org/10.1016/j.spa.2005.09.004}{Another approach to Brownian motion},
\emph{Stochastic Process. Appl.} \textbf{116} (2006), 279--292.

\bibitem{Ram}
S. Ramanujan,
\href{https://ramanujan.sirinudi.org/Volumes/published/ram21.pdf}{On certain
trigonometrical sums and their applications in the theory of numbers},
\emph{Trans. Cambridge Philos. Soc.} \textbf{22} (1918), 259--276.

\bibitem{SS}
E. M. Stein and R. Shakarchi,
\href{https://press.princeton.edu/books/hardcover/9780691113845/fourier-analysis}{\emph{Fourier Analysis: An Introduction}},
Princeton University Press, Princeton, 2003.

\bibitem{Tai}
M. H. Taibleson,
\href{https://press.princeton.edu/books/hardcover/9780691645162/fourier-analysis-on-local-fields}{\emph{Fourier Analysis on Local Fields}},
Princeton University Press, Princeton, 1975.

\bibitem{Urb}
K. Urbanik,
\href{https://doi.org/10.4064/sm-118-2-185-204}{A characterization of
probability measures by \(f\)-moments},
\emph{Studia Math.} \textbf{118} (1996), 185--204.

\bibitem{DLMF}
National Institute of Standards and Technology,
\emph{Digital Library of Mathematical Functions},
\href{https://dlmf.nist.gov/}{version 1.2.8 (15 September 2026)},
\href{https://dlmf.nist.gov/5.2#i}{\S5.2(i)},
\href{https://dlmf.nist.gov/25.2.E1}{Eq.~(25.2.1)} and
\href{https://dlmf.nist.gov/25.6.E1}{Eq.~(25.6.1)}.

\end{thebibliography}
\end{document}